\documentclass[11pt,reqno]{amsart}
\usepackage[a4paper,margin=1.1in]{geometry}

\usepackage[T1]{fontenc}
\usepackage{lmodern,amsmath,amssymb,amsthm,mathtools,booktabs}
\usepackage[expansion=false]{microtype}
\usepackage{hyperref}
\usepackage{xcolor}
\hypersetup{bookmarksopen,bookmarksopenlevel=1,colorlinks,linkcolor={red!50!black},citecolor={blue!50!black},urlcolor={blue!75!black},
  pdftitle={Tensor Product Multiplicity for Affine Lie Algebras via Laurent Phenomenon Algebras},
  pdfauthor={JiaRui Fei},pdfsubject={Tensor product multiplicities in affine type A}}

\numberwithin{equation}{section}
\allowdisplaybreaks

\newtheorem{maintheorem}{Theorem}

\newtheorem{theorem}{Theorem}[section]
\newtheorem{proposition}[theorem]{Proposition}
\newtheorem{corollary}[theorem]{Corollary}
\newtheorem{lemma}[theorem]{Lemma}
\theoremstyle{definition}
\newtheorem{example}[theorem]{Example}
\newcommand{\hd}{\operatorname{hd}}
\newcommand{\one}{\mathbf 1}
\newcommand{\Vertices}{\operatorname{Vert}}

\newcommand{\T}{\mathcal T}
\newcommand{\C}{\mathbb C}
\newcommand{\Q}{\mathbb Q}
\newcommand{\Z}{\mathbb Z}
\newcommand{\N}{\mathbb Z_{\ge0}}
\newcommand{\R}{\mathbb R}
\newcommand{\frakn}{\mathfrak n}
\newcommand{\tr}{\operatorname{tr}}
\newcommand{\Newt}{\operatorname{Newt}}
\newcommand{\arx}[1]{\href{https://arxiv.org/abs/#1}{arXiv:#1}}

\begin{document}

\title[Affine tensor products in type $A$]{Tensor Product Multiplicity for Affine Lie Algebras via Laurent Phenomenon Algebras}
\author{JiaRui Fei}
\address{School of Mathematical Sciences, Shanghai Jiao Tong University, China}
\email{jiarui@sjtu.edu.cn}
\thanks{The author was supported in part by the National Natural Science
Foundation of China (No. 12571038)}

\date{}
\dedicatory{}

\begin{abstract}
We present the tensor product algebra of $\widehat{\mathfrak{sl}}_k$ as an increasing union of upper Laurent phenomenon algebras indexed by root height. From their seeds we compute a nested family of rational polyhedral cones. For each tensor product multiplicity we give an explicit height at which the lattice points in a bounded slice index a basis of the dual multiplicity space. Our main application is Schur positivity in affine type $A$. Suppose two highest weights vary with
fixed sum and the smaller of their pairings with each positive real coroot weakly increases. By embedding each slice into the corresponding slice for the new weights, we show that no multiplicity decreases. We also characterize the constituents of tensor products in which both highest weights are multiples of the Weyl vector.
\end{abstract}
\maketitle
\setcounter{tocdepth}{1}
\tableofcontents

\section*{Introduction}

We use Laurent phenomenon algebras to compute tensor product
multiplicities in affine type $A$ by counting lattice points.
The duals of the multiplicity spaces form the homogeneous components
of the \emph{tensor product algebra} $\T$. For each $h\ge1$ we
construct a seed that presents its height truncation $\T_{\le h}$
as an upper Laurent phenomenon algebra (Theorem~\ref{main:A}).

The seed gives coordinates for a rational polyhedral cone
$\mathcal K_h$ (Theorem~\ref{main:B}). Its lattice points are the
least exponents of nonzero elements of $\T_{\le h}$ in a suitable
order on Laurent monomials. The facet inequalities depend only on
the rank and height. The three highest weights enter through linear
equations cutting out a bounded slice. Once $h$ reaches an explicit
bound, the lattice points of the slice index a basis of the dual
multiplicity space.

Let $\mathfrak g=\widehat{\mathfrak{sl}}_k$, $k\ge2$, with degree
derivation $\partial$. For a dominant integral weight $\lambda$,
let $V(\lambda)$ be the irreducible module of highest weight
$\lambda$. On its highest weight line $\partial$ acts by the
scalar $\lambda(\partial)$, the \emph{grade} of $\lambda$.
For three such weights write
\[ c_{\lambda,\mu}^{\nu}=\dim\operatorname{Hom}_{\mathfrak g}(V(\nu),V(\lambda)\otimes V(\mu)),\qquad \beta=\lambda+\mu-\nu . \]
We say that $\nu$ \emph{occurs} if $c_{\lambda,\mu}^{\nu}>0$.
We index the simple roots $\alpha_i$ and coroots $\alpha_i^\vee$
by $S=\Z/k\Z$, with $\alpha_i(\partial)=\delta_{i0}$.
In multidegrees we write $\lambda$ for its vector of Dynkin labels
$\lambda_i=\langle\lambda,\alpha_i^\vee\rangle$. Their sum is the
\emph{level}. The null root $\delta=\sum_i\alpha_i$ has grade one
and all labels zero. Set $Q=\bigoplus_i\Z\alpha_i$ and
$Q_+=\bigoplus_i\N\alpha_i$. The multiplicity vanishes unless
$\beta=\sum_i\beta_i\alpha_i\in Q_+$. In that case
$\beta_0=\lambda(\partial)+\mu(\partial)-\nu(\partial)$
and the \emph{height} of $\beta$ is $\operatorname{ht}\beta=\sum_i\beta_i$.

In finite type $A$ one rational polyhedral cone per rank suffices
to count all tensor product multiplicities \cite{BZ,KT}. With a linear
degree map and bounded slices, scaling the weights dilates a fixed
polytope, so the count grows at most polynomially. In affine type $A$
the imaginary roots force faster growth.

Take $\lambda=\mu=n\rho$ and $\beta=n\delta$, where the Weyl vector
$\rho$ has grade zero and all labels one. Let $\frakn_-$ be the Lie
algebra generated by the lowering operators $f_i$. We grade
$U=U(\frakn_-)$ by $\deg f_i=\alpha_i$. The integrability relations
have degrees $(n+1)\alpha_i$, so the multiplicity is $\dim U_{n\delta}$
(Proposition~\ref{rep:cutoff}). For each $j\ge1$ choose a nonzero
root vector of weight $-j\delta$. Their ordered products of degree
$n\delta$ are independent by the Poincar\'e--Birkhoff--Witt (PBW)
theorem and indexed by partitions of $n$. For $n\ge1$ there are at
least $2^{\lfloor\sqrt n\rfloor-1}$ such partitions, since we can
choose any subset of $2,\ldots,\lfloor\sqrt n\rfloor$ as parts and
complete the partition with ones.

Littelmann's path rule applies to all symmetrizable Kac--Moody
algebras \cite{Littelmann}. In affine type $A$, paths and
multipartitions describe branching functions \cite{FLOTW}. Crystals
admit descriptions by aperiodic multisegments \cite{JL} and by
polyhedral inequalities \cite[Theorems~4.3 and~4.9]{KanakuboA}.
The tensor product algebras in finite type $A$ admit upper cluster
algebra presentations \cite{Tensor}. In affine type $A$ the determinant
condition on periodic matrices produces exchanges with more than two
terms, leading us to the Laurent phenomenon algebras of Lam and
Pylyavskyy \cite{LP}.

\subsection*{Laurent phenomenon algebras and multiplicity cones}
By Proposition~\ref{rep:cutoff}, for $\beta\in Q_+$ the dual
multiplicity space consists of the forms $b\in U_\beta^*$ whose
extensions by zero satisfy
\[ b(f_i^{\lambda_i+1}u)=b(uf_i^{\mu_i+1})=0\qquad(i\in S,\ u\in U). \]
We record the two bounds by adjoining variables $t_i,s_i$ called
\emph{tags}. The products $\bigl(\prod_i t_i^{\lambda_i}s_i^{\mu_i}\bigr)b$
form the component of $\T$ of degree $(\lambda,\mu,\beta)$.
We call elements of $\T$ \emph{sections}. Multiplication of forms
is dual to the coproduct on $U$ (Section~\ref{rep:section}).

For $h\ge0$ let $\frakn_{\le h}$ be the quotient of $\frakn_-$
by the sum of the root spaces of weights $-\xi$ with
$\operatorname{ht}\xi>h$. The \emph{height truncation} $\T_{\le h}$
consists of sums of homogeneous sections whose forms $b$ factor
through $U(\frakn_{\le h})$. These subalgebras form the filtration
\[ \T_{\le0}\subseteq\T_{\le1}\subseteq\T_{\le2}\subseteq\cdots,\qquad \T=\bigcup_{h\ge0}\T_{\le h}. \]
The bound applies to individual PBW factors. Even at height one,
products of arbitrarily many simple root vectors survive.

For example, take $k=2$, $\lambda=\mu=\rho$ and $\beta=\delta$.
The words $f_0f_1,f_1f_0$ are independent since the Serre relations
have higher degree. Thus $c_{\rho,\rho}^{2\rho-\delta}=2$.
In the PBW basis $f_0f_1,[f_0,f_1]$, the product survives at
height one, whereas the bracket first appears at height two.
The corresponding slice grows from a point to the interval
$[0,1]$ (Example~\ref{cone:two}).

A \emph{seed} consists of algebraically independent variables, some
\emph{frozen} and the rest \emph{mutable}, with an \emph{ordinary
exchange polynomial} for each mutable variable. A \emph{mutation}
replaces one mutable variable by its normalized exchange polynomial
divided by that variable and updates the seed. The \emph{upper Laurent
phenomenon algebra} consists of rational functions that are Laurent
polynomials in the mutable variables of every reachable seed, with
polynomial coefficients in the frozen variables.

\begin{maintheorem}\label{main:A}
For $h\ge1$, $\T_{\le h}$ is a finitely generated factorial upper
Laurent phenomenon algebra with a homogeneous seed of
$k(h+2)-\lfloor h/k\rfloor$ variables, including the frozen ones.
Once a variable becomes mutable, its ordinary exchange polynomial
is independent of $h$ up to a scalar. The algebra $\T$ is factorial
and has the Laurent presentation of Proposition~\ref{src:tower}.
\end{maintheorem}

A \emph{cyclic interval} is a sequence of consecutive sites of $S$,
with repetitions allowed. Its \emph{width} is its length and its
\emph{content} is the sum of the corresponding simple roots.
Besides the tags, the seed has a \emph{mark} for each interval of
width between $1$ and $h$. The determinant condition forces
one omission at each width divisible by $k$.

To find a sufficient height, order $Q_+$ coefficientwise.
A PBW monomial of degree $\beta$ involves only roots $\xi\le\beta$.
Let $H(\beta)$ be the greatest height of such a positive root,
with $H(0)=0$. Positive roots are exactly the contents of nonempty
cyclic intervals. Let $b_*=\min_i\beta_i$ and let $l$ be the
length of the longest cyclic run of sites with $\beta_i>b_*$, or
zero if there are none. Then
\[ H(\beta)=kb_*+l\le k(b_*+1)-1 . \]

Let $M_h$ be the seed exponent lattice, $M_{h,\R}=M_h\otimes_\Z\R$
and $D_h\colon M_h\to\Z^S\oplus\Z^S\oplus Q$ the degree map.
For a translation-invariant total order on $M_h$, the \emph{head}
of a nonzero Laurent polynomial is its least exponent. We use the
\emph{width order} of Section~\ref{orders}, comparing wider intervals
first. Row reduction gives a basis with distinct heads in each degree.

A \emph{lower ideal} of positive roots contains every positive root below any of its
members. Each finite lower ideal defines a truncation by keeping
just the corresponding negative root spaces.

\begin{maintheorem}\label{main:B}
The heads of nonzero elements of $\T_{\le h}$ are exactly the
lattice points of a full-dimensional pointed rational
polyhedral cone $\mathcal K_h\subset M_{h,\R}$. Each
primitive facet inequality has the form
\[ m_j+\sum_{i\ {\rm mutable}}a_i m_i\ge0,\qquad j\ {\rm frozen},\qquad a_i\in\N . \]
We compute the facets from the seed (Proposition~\ref{prop:facets}).
The degree slices are bounded, and their lattice point counts are the
dimensions of the corresponding homogeneous components. In particular,
for $\beta\in Q_+$ and $h\ge\max\{1,H(\beta)\}$,
\[ c_{\lambda,\mu}^{\nu}=\#\{m\in\mathcal K_h\cap M_h:D_hm=(\lambda,\mu,\beta)\}. \]
Extension by zero embeds $\mathcal K_h$ in $\mathcal K_{h+1}$ and
induces a bijection on the lattice points of this slice once $h\ge
H(\beta)$. Moreover, $\T_{\le h}$ degenerates flatly to
$\C[\mathcal K_h\cap M_h]$.

The same counting rule applies to every finite lower ideal in the
induced coordinates and order (Section~\ref{sec:energy}). One homogeneous
basis of $\T$ restricts to a basis of each truncation.
In every reachable seed of $\T_{\le h}$ this basis has distinct
heads for every translation-invariant total order. For a suitable
order the cone of heads is a unimodular image of $\mathcal K_h$.
A single section determines which linear functionals attain their
minima uniquely at these heads on the respective Newton polytopes
(Proposition~\ref{prop:allseeds}).
\end{maintheorem}

The positive roots $\xi\le\beta$ form the smallest lower ideal
preserving all sections of root degree $\beta$
(Corollary~\ref{energy:min}).

The Jacobian of the seed coordinates determines the exchanges
(Section~\ref{src:chains}). After inverting the frozen variables
we realize every exponent as a head. We use the determinant
equation at widths divisible by $k$ and a bracket preserving
both filtrations at intervening widths (Section~\ref{negproof}).
For each head we choose a section whose Newton polytope lies in
that of every other section with this head \cite{Theta}. It minimizes
all pole orders at once, so regularity along the frozen divisors
gives the facet inequalities.

\subsection*{An application to Schur positivity}
In Section~\ref{sec:comparison} we use the facets of $\mathcal K_h$
to prove \emph{Schur positivity} by comparing two slices.
Let $\lambda,\mu,\lambda',\mu'$ be dominant integral weights with
$\lambda+\mu=\lambda'+\mu'$. Extend their Dynkin labels
periodically to $\Z$ and write $\lambda(I)=\sum_{i\in I}\lambda_i$
for an interval $I$, counting repetitions. Consider
\begin{equation}\tag{R}\label{eq:realorder}
 |\lambda'(I)-\mu'(I)|\le|\lambda(I)-\mu(I)|
               \qquad\text{for every finite interval }I\subset\Z.
\end{equation}
Equivalently, the smaller pairing with each positive real coroot
does not decrease. These coroots are the sums of simple coroots over
intervals of length not divisible by $k$. Dividing the inequalities
for length $nk+1$ by $n$ and letting $n\to\infty$ gives the
inequality for one period and hence for every multiple of $k$.

By a \emph{common addition} we mean translating all four weights
by the same dominant integral weight. A \emph{repetition} concatenates
$m\ge1$ copies of each label vector, changing the period to $mk$,
and sets all grades to zero.

\begin{maintheorem}[Schur positivity]\label{thm:balance}
For every $k\ge2$, condition \eqref{eq:realorder} implies an embedding
\[ V(\lambda)\otimes V(\mu)\ \hookrightarrow\ V(\lambda')\otimes V(\mu'). \]
At every height $h$ there is an integral piecewise affine embedding
of the entire real slice of $\mathcal K_h$ of degree
$(\lambda,\mu,\beta)$ into the slice of degree
$(\lambda',\mu',\beta)$. These embeddings compose under successive
comparisons and restrict to the cones of all lower ideals within
height $h$. A piecewise unimodular change of coordinates turns
them into translations preserving every mark exponent.

Conversely, \eqref{eq:realorder} is necessary if the module embedding
holds after every repetition and common addition. Let $a\ge b$ be the
original levels. Set $r=\lceil b/(a-b)\rceil$ if $a>b$ and $r=0$
otherwise. It suffices to test
\eqref{eq:realorder} on intervals of length at most $(r+1)k$.

For a criterion in finite type $A$, repeat each label vector $r+2$
times, add $a((r+2)k-1-j)$ at site $j$ starting at $j=0$, and
delete the last site. Then \eqref{eq:realorder} holds exactly when
every constituent of the first finite type tensor product occurs in
the second.
\end{maintheorem}

Replacing both weights by their average, when integral, never decreases
a multiplicity. At positive levels the gain for $V(\lambda+\mu-m\delta)$,
$m\ge2$, is at least the number of sites with exactly one positive
label (Theorem~\ref{thm:strict}). If $q$ divides the total level,
Corollary~\ref{cor:sort} constructs a product containing all products
of $q$ factors with a given sum of highest weights.

In finite type $A$, Dobrovolska and Pylyavskyy \cite{DP} proved
support containment, and Speyer \cite{Speyer} proved the Schur
positivity conjecture of Lam, Postnikov and Pylyavskyy.
Chari, Fourier and Sagaki \cite{CFS} formulated the comparison in
terms of coroots for finite-dimensional simple Lie algebras.
Theorem~\ref{thm:balance} answers Question~1 of Biswal and Gaussent
\cite{BG} and proves Conjecture~3 of Biswal and Jeralds \cite{BJ}
in affine type $A$.

Matrix inversion interchanges the factors and preserves every mark
exponent in the \emph{inversion order} of Section~\ref{sec:invorder}.
For each primitive inward facet normal $v$ of the cone in this
order, the sequence $v_{t_i}-v_{s_i}$ is constant or differs from
a constant by the indicator of a cyclic interval. Thus
\eqref{eq:realorder} lets us translate the tag exponents alone.
Proposition~\ref{prop:transition} carries this translation back to the
width order. In Example~\ref{ex:twosite} the map $t\mapsto t+1$
embeds $[0,1]$ in $[0,2]$.

\subsection*{One cone for all positive levels}
Near the top of a null-root string, changing one tensor factor
lets us bound the height independently of both levels.

Let $a\ge b>0$ be the levels of $\lambda,\mu$, respectively, and
assume $\beta\in Q$. The \emph{null-root string} $\nu+\Z\delta$
has a highest occurring weight $\nu^\circ=\nu+r\delta$, its
\emph{top}, by Kac and Wakimoto \cite[p.~171]{KW}
(see \cite[Lemma~26]{Ressayre}). The \emph{depth} of
$\nu^\circ-d\delta$ is $d$, the drop in grade from the top.
Even at depth zero the least height sufficient for the original
weights is unbounded.

\begin{maintheorem}\label{main:D}
Let $D\in\N$. We can compute dominant integral weights
$\lambda',\nu'$ such that $\nu'+r\delta$ is the top of
$\nu'+\Z\delta$ in $V(\lambda')\otimes V(\mu)$.
For $\beta'_d=\lambda'+\mu-\nu'-(r-d)\delta$
and $h=k^2(D+13)-1$ we have
\[ c_{\lambda,\mu}^{\nu^\circ-d\delta} =\#\{m\in\mathcal K_h\cap M_h:D_hm=(\lambda',\mu,\beta'_d)\} \qquad(0\le d\le D). \]
The level of $\lambda'$ lies between $\min\{a,(D+1)b\}$
and $a$. At each of these depths, suitable Weyl group elements identify
the two dual multiplicity spaces with the same subspace of $V(\mu)$.
\end{maintheorem}

In Section~\ref{sec:change} we compute the top using Ressayre's
inequalities \cite{Ressayre}. An inequality that is tight at the top
bounds the loop modes acting on the multiplicity spaces. We then
shorten an affine Weyl translation while preserving the kernels
that define those spaces. In Example~\ref{ex:shortchange} the least
height at the top drops from $4n-3$ to $11$.

The formula for the top also proves Conjecture~2 of Biswal and
Jeralds \cite{BJ} in affine type $A$. For integers $m\ge n\ge0$,
$V(\nu)$ occurs in $V(m\rho)\otimes V(n\rho)$ if and only if
$\nu-m\rho$ is a weight of $V(n\rho)$
(Corollary~\ref{cor:weyl}).

\section{The tensor product algebra and periodic matrices}\label{rep:section}

\subsection{The two filtrations}
We work over $\C$ and abbreviate $\T_{\le h}$ to $R_h$.
Recall that $\deg f_i=\alpha_i$ in $U=U(\frakn_-)$. Its restricted dual
$C=\bigoplus_{\beta\in Q_+}U_\beta^*$ has the commutative product
dual to the coproduct. For $b\in C$ define
\[ (D_i^L b)(u)=b(f_i u),\qquad (D_i^R b)(u)=b(u f_i). \]
Both derivations decrease the degree by $\alpha_i$. Set
\[ F_{\lambda,\mu}C=\bigcap_i\ker(D_i^L)^{\lambda_i+1} \cap\bigcap_i\ker(D_i^R)^{\mu_i+1},\qquad \T=\bigoplus_{\lambda,\mu\in\N^S}t^\lambda s^\mu F_{\lambda,\mu}C . \]
Here $t^\lambda=\prod_i t_i^{\lambda_i}$, and similarly for $s^\mu$.
The Leibniz rule makes $\T$ a subalgebra of $C[t,s]$. The grading group is
$\Z^S\oplus\Z^S\oplus Q$.

For $k=2$ let $b_{ij}$ be the functional dual to $f_if_j$
for $i\ne j$. Then $t_i s_j b_{ij}\in\T$. Multiplying by the
remaining tags brings both sections to degree $(\rho,\rho,\delta)$.

Let $N_h=\exp\frakn_{\le h}$ for $h\ge0$.
Pairing with distributions at the identity identifies $C_h=\C[N_h]$ with
the restricted dual of $U(\frakn_{\le h})$. In exponential coordinates the
symmetrized PBW monomials act by constant-coefficient differentiation at the
origin, so the pairing is perfect in each degree. The inclusion $C_h\subset
C$ respects multiplication and the derivations. We have
$R_h=\T\cap C_h[t,s]$, with $R_0=\C[t,s]$.

\begin{proposition}\label{rep:cutoff}
Let $\lambda,\mu$ be dominant integral weights, $\beta\in Q_+$
and $h\ge H(\beta)$. If $\nu=\lambda+\mu-\beta$ is dominant, then
\[ (R_h)_{\lambda,\mu,\beta}\simeq \operatorname{Hom}_{\widehat{\mathfrak{sl}}_k}(V(\nu),V(\lambda)\otimes V(\mu))^*. \]
Otherwise this component vanishes. Moreover $\T=\bigcup_h R_h$.
\end{proposition}
\begin{proof}
Fix highest weight vectors in both factors. By complete reducibility in the
integrable category $\mathcal O$ \cite[Ch.~10]{Kac}, the diagonal
$\frakn_-$-coinvariants of the tensor product are the direct sum of the
highest weight lines of its irreducible summands.
Since $V(\lambda)=U/\sum_i U f_i^{\lambda_i+1}$, the map $a\otimes
b\mapsto\mathsf S(a)b$, where $\mathsf S$ is the antipode of $U$,
identifies the coinvariants with
\[ U\Big/\Big(\sum_i f_i^{\lambda_i+1}U+\sum_i U f_i^{\mu_i+1}\Big). \]
The inverse sends $u$ to $[1\otimes u]$, since in the coinvariants we
have $[f_i a\otimes b]=-[a\otimes f_i b]$. On dualizing the component of
degree $\beta$ we recover the two kernel conditions. By the loop
realization below, the positive roots are the contents of nonempty
cyclic intervals. An interval of content $\le\beta$ makes at most
$b_*$ full turns. After $b_*$ turns it can visit only sites with
$\beta_i>b_*$. Following the full turns by a longest such run
gives an interval of maximal length $kb_*+l$, possibly zero. The kernel of
$U\to U(\frakn_{\le h})$ is generated by
root spaces of height greater than $h$. It therefore vanishes in
degree $\beta$ and all lower degrees. This proves both assertions.
\end{proof}

\subsection{Periodic matrices and the determinant}
We choose polynomial coordinates on $N_h$ in which the two families
of derivations act by elementary row and column operations.
Represent $f_i$ by the sum of the matrix units in positions
$(j,j+1)$ for $j\equiv i\bmod k$.
In an upper unitriangular matrix $g$ invariant under shifting
both indices by $k$, write $a_{i,n}=g_{i,i+n}$. Thus
$a_{i,0}=1$ and $a_{i,n}=0$ for $n<0$.
Truncating the matrices and their products to the bands $0\le n\le h$
defines a unipotent group $G_h$.
The entry $a_{i,n}$ has degree
$\alpha_i+\cdots+\alpha_{i+n-1}$ for $n>0$. For $1\le n\le h$ we have
\begin{equation}\label{rep:actions}
 D_j^L a_{i,n}=\mathbf1_{j=i}a_{i+1,n-1},\qquad
 D_j^R a_{i,n}=\mathbf1_{j=i+n-1}a_{i,n-1},
\end{equation}
where $\mathbf1$ denotes the indicator and indices are read modulo $k$.

Choose row representatives $0,\ldots,k-1$.
In the $k\times k$ loop matrix $g(z)$ the entry $a_{i,n}$
contributes $a_{i,n}z^{\lfloor(i+n)/k\rfloor}$ in row $i$
and column $i+n\bmod k$. The exponent of $z$ counts visits to
site $k-1$ in the interval, whereas the grade of its content counts
visits to site $0$. Set
\[ q=\lfloor h/k\rfloor,\qquad d_m=[z^m]\det g(z)\quad(1\le m\le q). \]
These coefficients are well defined in the band quotient. In each
determinant term contributing to $z^m$ the widths sum to $mk$, and the
combined interval content is $m\delta$.

With the sign convention above, the Chevalley involution identifies
$\frakn_-$ with the positive part of the loop realization
\cite[Chs.~6--7]{Kac}. The central term of the loop bracket vanishes
on this subalgebra. The off-diagonal matrix units give the real
root spaces, with arbitrary entries on each band of width $n$
for $k\nmid n$. The imaginary root spaces are the traceless
diagonal loops on the bands of width $mk$. Thus every positive
root is the content of a cyclic interval, and
$\log\det=\tr\log$ through order $q$ identifies $N_h$ with
the subgroup of $G_h$ defined by $d_1=\cdots=d_q=0$.
We refer to these equations as the \emph{determinant-one condition}.

For $k=h=2$ the first determinant equation reads
\[ a_{0,2}+a_{1,2}=a_{0,1}a_{1,1}. \]
By \eqref{rep:actions}, the functions $a_{0,2}$ and $a_{1,2}$ are
dual to $f_0f_1$ and $f_1f_0$, respectively. For instance,
$D_0^L a_{0,2}=a_{1,1}$ and $D_1^L a_{0,2}=0$.
The sum $a_{0,2}+a_{1,2}$ is a product of two width-one entries
and vanishes on the bracket. Eliminating $a_{1,2}$ gives a basis
$a_{0,1}a_{1,1},a_{0,2}$ adapted to the two heights. Only the first
function factors through $N_1$.

\subsection{Prime elements of the Rees algebra}
For $0\ne b\in C_h$ let $d_i^L(b)$ be the largest integer $j$
with $(D_i^L)^jb\ne0$, and define $d_i^R(b)$ similarly.
The \emph{minimal lift} of $b$ is
$\widetilde b=t^{d^L(b)}s^{d^R(b)}b$.

\begin{lemma}\label{rep:ufd}
The algebra $R_h$ is factorial and its only units are the nonzero scalars. Every tag is prime,
as is the minimal lift of each prime of $C_h$.
\end{lemma}
\begin{proof}
Since $N_h$ is an affine space in exponential coordinates, $C_h$
is a polynomial ring. Write $B=C_h[t_i^{\pm1},s_i^{\pm1}:i\in S]$.
For each left tag define
\[ v_i^L\Big(\sum_{\lambda,\mu} t^\lambda s^\mu b_{\lambda,\mu}\Big) =\min_{b_{\lambda,\mu}\ne0} \big(\lambda_i-d_i^L(b_{\lambda,\mu})\big). \]
By the Leibniz rule in characteristic zero,
$d_i^L(bc)=d_i^L(b)+d_i^L(c)$ for nonzero $b,c$. Hence $-d_i^L$
extends to a valuation
on $\operatorname{Frac} C_h$. The formula for $v_i^L$ is its Gauss
extension. Define $v_i^R$ analogously. Then $R_h$ consists of the
elements of $B$ on which all these valuations are nonnegative.
Inverting all tags recovers $B$.

The valuation vector of each tag is the corresponding unit vector.
Thus $t_i$ divides $b\in R_h$ exactly when $v_i^L(b)>0$, and similarly
for $s_i$. For each prime of $B$ there is a unique Laurent
monomial in the tags that makes all its valuations zero. The resulting
element is prime in $R_h$, since division by it in $B$
preserves every valuation. Factoring in $B$ and normalizing
in this way leaves only a tag monomial with nonnegative exponents
and a scalar. For a unit, the exponents must vanish since the inverse also
lies in $R_h$. For primes in $C_h$ this normalization is the minimal
lift.
\end{proof}

\section{The determinant-one seed at arbitrary height}\label{src:chains}

At each width divisible by $k$ the determinant-one condition
expresses one entry in terms of the others. We arrange consecutive minors in
chains so that expansion along the upper right corner takes us
one step down a chain. If this step leads to an omitted entry,
a scalar derivative lets us skip it. The resulting coordinates
are prime in $R_h$, and their Jacobian determines the exchanges.

\subsection{Marked minors}
Assume $h\ge2$. A \emph{node} $(i,n)$ consists of a starting site $i\in
S$ and a width $1\le n\le h$. At a width $mk$, called a \emph{trace},
the equation $d_m=0$ expresses $\sum_i a_{i,mk}$ in terms of narrower
bands. We omit the node
$(p_m,mk)$ with $p_m=-\lfloor mk/2\rfloor\bmod k$.
Successive elimination of $a_{p_m,mk}$ leaves independent
polynomial coordinates indexed by the remaining nodes.

For $1\le n\le h$ let $r=\lceil n/2\rceil$ and
$d=\lfloor n/2\rfloor+1$. On $G_h$ take the consecutive minor
\[ M_{i,n}=\det(a_{i+u,d+v-u})_{0\le u,v<r}. \]
Its top right entry is $a_{i,n}$.
For $n\ge3$ the \emph{predecessor} of $(i,n)$ is
$(i+1,n-2)$. The nodes form $2k$ chains indexed by the pairs
\[ L(i,n)=i+\lfloor(n-1)/2\rfloor,\qquad J(i,n)=i+\lfloor n/2\rfloor \pmod k . \]
Here $L$ indexes the last row of the minor and $J$ the site
preceding its first column. The pair is constant along each
chain, of the form $(j,j)$ for odd widths and $(j,j+1)$
for even widths. We read a chain in order of increasing width,
skipping the omitted nodes.

To restore the corner expansion along a chain, we differentiate once for
each omission. For a remaining node $v=(i,n)$, let $A(v)$ consist of the
indices $m$ of the omissions preceding $v$ on its chain.
On $G_h$ let $Z_m$ be the derivation induced by multiplication
by the scalar matrix $(1+\epsilon z^m)\mathrm{Id}$, where
$\epsilon^2=0$. Thus $Z_m(a_{i,n})=a_{i,n-mk}$.
The $Z_m$ commute with one another and with the simple root actions.
We differentiate on $G_h$ before restricting to $N_h$, since
scalar multiplication changes the determinant. Define
\begin{equation}\label{src:minors}
 P_v=\left.\left(\prod_{m\in A(v)}Z_m\right) M_{i,n}
             \right|_{\det=1},\qquad
 X_v=X_{i,n}=t_{L(i,n)}s_{J(i,n)}P_v .
\end{equation}
The \emph{extended variables} are the tags and the \emph{marks}
$X_v$. We freeze the last mark on each nonempty
chain and both tags of any empty chain. We call the frozen
variables \emph{terminals}. All other variables are \emph{mutable}.

The root degree of $X_v$ is the sum of the interval contents
at $v$ and at all earlier marked nodes on its chain.
Indeed all determinant terms have the same content, determined
by their row and column sets. Expansion along the upper right entry splits
this content into that of the entry and that of its cofactor.
Each $Z_m$ subtracts $m\delta$, cancelling exactly the
contribution of the corresponding omission.

\begin{proposition}\label{src:triangle}
For $v=(i,n)$, the polynomial $P_v$ is affine linear in
$a_{i,n}$. Its coefficient is, up to sign, $P_u$ at the
previous marked node $u$ on the chain, or $1$
if there is none. Each $X_v$ is the minimal lift of $P_v$, and the
$X_v$ are pairwise nonassociate primes.
\end{proposition}

\begin{proof}
The upper right corner is the only entry of width $n$ in $M_{i,n}$.
Its cofactor is $\pm M_{i+1,n-2}$, interpreted as $1$ for $n=1,2$.
Terms in which a scalar derivation acts on that entry involve only smaller
widths. If the predecessor is omitted at width $mk$, then $Z_m
M_{p_m,mk}=\pm M_{p_m+1,mk-2}$, since only the corner contributes to this
derivative. The earlier
derivations commute with $Z_m$, so we can repeat this step until we reach
a marked node or the start of the chain. Elimination at smaller widths
leaves the coefficient of $a_{i,n}$ equal to $\pm P_u$ or $1$, which
is nonzero by induction. The corner entries therefore distinguish the
$P_v$
up to scalars.

The left simple root subgroup at $i$ adds a multiple of the next row to
each row congruent to $i$ modulo $k$. Row operations undo all these
additions except possibly the one in the last row. Thus the left degree is
at most one at $L(i,n)$ and zero elsewhere. Column operations give the
analogous right bound at $J(i,n)$. Both actions commute with the scalar
derivations and preserve $N_h$.

The $f_i$ generate the Lie algebra of $N_h$, so the simple root
subgroups generate $N_h$. Only constants are invariant under all left
actions or all right actions. The nonconstant $P_v$ must therefore attain
both degree bounds. The left degrees add under multiplication, so in any
factorization of $P_v$ all but one factor have every left degree zero and
are constant. Hence $P_v$ is irreducible in $C_h$, and its minimal lift
$X_v$ is prime by Lemma~\ref{rep:ufd}.
\end{proof}

\subsection{Recovering the exchanges from divisors}
Where all seed coordinates are nonzero, successive corner expansions
recover the matrix entries. Which Laurent polynomials extend across
the coordinate divisors? At a frozen coordinate regularity simply
excludes negative powers. At a mutable coordinate $x_i$, the
coefficient of each power $x_i^{-j}$ with $j>0$ must be divisible
by the $j$-th power of an exchange polynomial. We recover this
polynomial from the divisor $x_i=0$.

We use the Laurent phenomenon (LP) conventions of
\cite[Section~2]{LP}. Over a field $K$ of characteristic
zero let $x_1,\ldots,x_r$ be mutable and $f_1,\ldots,f_c$
frozen, with $S_0=K[f_1,\ldots,f_c]$.
The \emph{ordinary exchange polynomial} $F_i$ is irreducible in the
other variables over $S_0$ and divisible by no mutable variable.
To obtain the \emph{normalized exchange polynomial} $\widehat F_i$, we
divide $F_i$ by a monomial in the other mutable variables. We choose the
monomial so that for each $j\ne i$ the substitution $x_j=F_j/y$ in
$\widehat F_i$ produces a Laurent polynomial indivisible by $F_j$, where
$y$ is an indeterminate. Mutation replaces $x_i$ by $\widehat
F_i/x_i$.

The \emph{upper bound} is the intersection of
$S_0[x_1^{\pm1},\ldots,x_r^{\pm1}]$ with the Laurent rings of all one-step
mutations. Replacing $\widehat F_i$ by $F_i$ leaves the intersection
unchanged. By the LP starfish theorem \cite[Theorem~1.3]{Starfish}, the
upper bound equals the \emph{upper LP algebra}, the intersection over all
reachable seeds. The next lemma recovers the exchange polynomials from the
orders of vanishing of a differential form. A similar Jacobian calculation
appears in the study of symmetric branching \cite[Section~4]{Starfish}.

\begin{lemma}\label{src:star}
Let $R$ be a factorial $K$-domain and let $z=(x,f)$ be a tuple
of algebraically independent, pairwise nonassociate primes in $R$.
Suppose that $R[(\prod_j z_j)^{-1}]=K[z_j^{\pm1}:j]$, and that at
each prime $(z_j)$ the local ring of $R$ is the local ring of a
prime divisor on a smooth $K$-variety. We measure the order of
$\omega_z=\bigwedge_j dz_j$ relative to a local generator of
top forms. Suppose
\[ \operatorname{ord}_{(x_i)}(\omega_z)=1,\qquad \operatorname{ord}_{(f_a)}(\omega_z)=0 . \]
For each $i$ invert the other coordinates $z_j\ne x_i$, and contract
$(x_i)$ to $B_i=K[z_j^{\pm1}:z_j\ne x_i]$ in this localization.
The contraction is principal. It has an irreducible polynomial generator
$F_i$ divisible by no coordinate, unique up to a nonzero scalar. The
$F_i$ are ordinary LP exchange polynomials,
and $R$ is the full upper LP algebra of the resulting seed over $S_0$.
\end{lemma}

\begin{proof}
Fix $x=z_j$, let $B=K[z_\ell^{\pm1}:\ell\ne j]$, and let $D$
denote the divisor $x=0$ on the smooth local model. Its centre
$\mathfrak p$ on $\operatorname{Spec} B[x]$ contains $x$.
If this centre has codimension $d$, then
$\operatorname{ord}_{D}(\omega_z)\ge d-1$.
Indeed, at the generic point of the centre choose $d$ regular
parameters and complete their differentials to a volume form using
lifts of a separating transcendence basis of the residue field.
Each parameter has the form $xu$ in the local ring at the generic point of
$D$. In the wedge of the differentials $u\,dx+x\,du$, at most one factor
can contribute $dx$. For $d=1$ the two discrete valuation rings in the
common fraction field coincide, so the order is zero. A frozen prime thus
has centre $(x)$ and the ordinary $x$-adic valuation. For a mutable
prime $d=2$, whence $\mathfrak p=(x,F)$ with $F\in B$ irreducible.

Let $m=\operatorname{ord}_D(F)\ge1$, and write $F=x^m u$.
The parameters $x,F$ give
$dx\wedge dF=x^m dx\wedge du$.
The order of $\omega_z$ along $D$ is one, so $m=1$. For $y=F/x$, the
differential $d\bar y$ must be independent of the differentials of a
separating transcendence basis of $\operatorname{Frac}(B/(F))$, or the
order would be at least two. Hence $\bar y$ is transcendental over this
field. Consequently for $g=\sum_j b_jx^j$ in $B[x^{\pm1}]$,
\begin{equation}\label{src:ord}
  \operatorname{ord}_D(g)=
        \min_{j:b_j\ne0}\bigl(\operatorname{ord}_F(b_j)+j\bigr).
\end{equation}
After writing $x=F/y$, terms of minimum order have distinct powers
of the transcendental residue $\bar y$, so they cannot cancel.

Multiply each $F$ by a Laurent monomial in $B$ to obtain its
primitive polynomial representative $F_i$. It is irreducible in the
polynomial ring, independent of $x_i$, and divisible by no coordinate.
These are the LP seed axioms. The mutated variable $\widehat F_i/x_i$
differs from $F_i/x_i$ by a Laurent monomial unit
in the other mutable variables. With $C_i=S_0[x_\ell^{\pm1}:\ell\ne i]$
the adjacent ring is therefore $C_i[(F_i/x_i)^{\pm1}]$.
A Laurent polynomial $\sum_j b_jx_i^j$ with $b_j\in C_i$ lies in this ring exactly when
$F_i^{-j}$ divides $b_j$ for every $j<0$.
Divisibility may be checked after inverting the frozen variables, since
$F_i$ is coprime to each of them. Thus regularity at $(x_i)$ in
\eqref{src:ord} is equivalent to membership in the adjacent Laurent ring.
The frozen valuations impose
polynomial dependence on the frozen variables in the initial chart.
By factoriality any pole of an element Laurent in all $z_j$ lies
along a coordinate prime. This proves equality with the upper bound,
hence with the upper LP algebra.
\end{proof}

\subsection{The upper Laurent phenomenon algebra}
\begin{theorem}\label{src:seed}
For every $k\ge2,\ h\ge2$, the coordinates \eqref{src:minors}
together with the tags give a homogeneous upper LP presentation
of $R_h$ over the polynomial ring in the frozen coordinates.
The ordinary exchange polynomials are the primitive generators of the
contracted ideals in Lemma~\ref{src:star}. They can be computed by
elimination. The total number of
extended coordinates is $k(h+2)-q$. There are $2k$ frozen primes
for $k\ge3$ and five for $k=2$.
\end{theorem}

\begin{proof}
Inverting the tags in $R_h$ leaves $C_h[t_i^{\pm1},s_i^{\pm1}:i\in S]$.
The triangular equations of Proposition~\ref{src:triangle} express each
independent entry in terms of the seed variables, with only tags and earlier
marks in the denominator. Inverting the marks as well therefore recovers the
coordinate ring of the seed torus. The extended variables generate the
function field and their number equals its transcendence degree, so they are
algebraically independent.

Let $da$ denote the wedge of the differentials of the independent entries
and $dt\,ds$ that of the tags. The form
\[ \omega_0=(\prod_i t_i s_i)\,da\wedge dt\,ds \]
is a local generator of the top differential forms at each coordinate prime. At a
minor prime this follows by inverting all tags. At the prime of a tag
$\tau\in\{t_i,s_i\}$ we invert the other tags. The corresponding derivation
$D$ has a slice $a_{i,1}$, since $D a_{i,1}=1$. Replacing each other
independent matrix entry $b$ by
$\sum_{j\ge0}(-a_{i,1})^jD^j b/j!$ makes it invariant.
These are triangular changes with unit diagonal since $D$ lowers
width and the other width-one entries are invariant. The localized Rees
algebra is polynomial in these
invariants, $\tau$ and $\tau a_{i,1}$ over the Laurent ring in the other
tags. Since $\tau\,da_{i,1}\wedge d\tau=d(\tau a_{i,1})\wedge d\tau$, the
assertion follows. Both charts are smooth.

By triangularity, the Jacobian determinant of the $P_v$ in the independent
entries is the product of the corner coefficients. Up to sign the
nonconstant coefficients are the $P_v$ for which $X_v$ is mutable, each
occurring once as the coefficient in the next minor on its chain.
Including the tags and cancelling along each nonempty chain
leaves one factor $t_Ls_J$ per chain. Among the $2k$ pairs
each tag occurs twice. For $k\ge3$ all chains begin at width
one or two. For $k=2$ the omitted nodes $(m,2m)$ exhaust
the chain with tag pair $(1,0)$. The other three chains are
nonempty. Writing $z=(x,f)$ for the mutable and frozen
coordinates, we obtain
\[ \bigwedge_j dz_j =\pm\left(\prod_{z_j\ {\rm mutable}}z_j\right)\omega_0 . \]
This verifies the orders in Lemma~\ref{src:star}, including order zero at
$t_1,s_0$ in period two. The lemma applies since $R_h$ is factorial.

For a mutable $x$, the contraction is computed in the matrix
chart if $x$ is a minor and in the polynomial chart just constructed
if it is a tag. In either case adjoin indeterminates for the
other seed variables, their defining equations and an inverse
to their product. Set $x=0$ and eliminate the matrix or
slice coordinates. The resulting Laurent ideal is principal
by Lemma~\ref{src:star}. The grading torus preserves $(x)$ and the
polynomial ring in the other coordinates. It therefore acts by scalars on
the primitive generator of the contracted ideal. Both the exchange
polynomial and the mutated variable are homogeneous.
\end{proof}

At height one, $D_i^L=D_i^R=\partial/\partial a_i$, where $a_i=a_{i,1}$.
A basis monomial $t^\lambda s^\mu
a^u$ therefore satisfies $u_i\le\min(\lambda_i,\mu_i)$.
The algebra is the polynomial ring on $t_i,s_i,t_i s_i a_i$, and
all $3k$ variables are terminals in its rank-zero seed.

\begin{example}\label{src:two}
Return to the period-two example at height two. The omission is
$(1,2)$. The five frozen variables are $t_1,s_0$ and
\[ U_0=t_0s_0a_{0,1},\qquad U_1=t_1s_1a_{1,1},\qquad W=t_0s_1a_{0,2}. \]
Multiplying the determinant equation by $t_0t_1s_0s_1$ gives
\[ F=U_0U_1-t_1s_0W=t_0s_1\,(t_1s_0a_{1,2}). \]
The factor in parentheses is a minimal lift. Hence $F$ belongs
to the contracted ideals for both mutable tags $t_0,s_1$.
It generates each ideal by Lemma~\ref{src:star}, since it is linear
in $W$ with coprime coefficients and thus irreducible.
The normalized exchanges are $F/s_1$ and $F/t_0$, respectively.
Mutating either tag introduces the same variable $t_1s_0a_{1,2}$,
the lift of the entry we eliminated. The two sections of degree
$(\rho,\rho,\delta)$ chosen in Section~\ref{rep:section} are now
$U_0U_1$ and $t_1s_0W$.
\end{example}

\subsection{Recursive computation of the exchanges}

The triangular form of the minors allows us to bypass elimination in Theorem~\ref{src:seed}.
Write $\operatorname{prim}(L)$ for the polynomial obtained from a
nonzero Laurent polynomial $L$ by translating its support so that
each coordinate minimum is zero. Scalars in exchanges are immaterial.

\begin{proposition}\label{src:recursive}
For $k\ge3$ the tag exchanges at $h\ge2$ are
\[ F_{t_i}=F_{s_{i+1}} =X_{i,1}X_{i+1,1}-t_{i+1}s_i X_{i,2}. \]
In period two use Example~\ref{src:two}. For a mutable mark
$X_u$, let $v=(i,n)$ be the next marked node on its chain. Write
$X_v=\pm X_u a_{i,n}+B_v$. Use Proposition~\ref{src:triangle} to express
$B_v$ in the tags and marks of smaller width and set
$B_v^0=B_v|_{X_u=0}$. Then
\begin{equation}\label{src:recursiveeq}
                 F_{X_u}=\operatorname{prim}(X_v-B_v^0).
\end{equation}
In particular $B_v^0$ is a nonzero Laurent polynomial.
\end{proposition}
\begin{proof}
In the first formula the binomial equals $t_i s_{i+1}\cdot
t_{i+1}s_i(a_{i,1}a_{i+1,1}-a_{i,2})$. The second factor belongs to $R_h$
by \eqref{rep:actions}. The binomial thus lies in both contractions and
generates them by irreducibility.

For the second formula, note that $X_u$ is terminal through height
$n-1$. Solving for the entries of smaller width therefore requires no
division by $X_u$. The marks $X_u,X_v$ have the same two tags, giving
the stated coefficient. With all other coordinates inverted,
$a_{i,n}$ is regular since all tags there are units. Hence
$X_v-B_v^0$ belongs to the contraction at $X_u$.
If $B_v^0=0$ the contraction would contain a unit.
Otherwise the relation is irreducible in the Laurent ring in the other variables,
being monic linear in the independent variable $X_v$ before that
variable is inverted. Lemma~\ref{src:star} gives \eqref{src:recursiveeq}.
\end{proof}

\subsection{Passage to the full tensor product algebra}

The coordinate sets are nested, and every nonempty chain contains infinitely
many marks. For $k\ge3$, consecutive widths on a chain differ by two and
cannot both be multiples of $k$. For $k=2$, all omissions lie on the
empty chain with tag pair $(1,0)$.
Thus all variables eventually become mutable except for $t_1,s_0$
in period two. Write $S_\infty=\C[t_1,s_0]$ in this case and
$S_\infty=\C$ otherwise.

\begin{proposition}\label{src:tower}
Each $R_h$ is \emph{factorially closed} in $R_{h+1}$. That is, if
$a,b\in R_{h+1}$ and $0\ne ab\in R_h$, then $a,b\in R_h$. The union
$\T$ is factorial. Once $x$ is mutable its ordinary exchange $F_x$ is
independent of further increases in height, up to scalar.
Let $L_\infty$ be
the Laurent polynomial ring over $S_\infty$ in all eventually
mutable variables. Let $L_{\infty,x}$ be the same Laurent ring with
$F_x/x$ in place of $x$. Then
\[ \T=L_\infty\cap\bigcap_x L_{\infty,x}. \]
The intersection is unchanged if we include all Laurent rings obtained by
mutating in any finite set of directions and treating the other eventually
mutable variables as invertible coefficients.
\end{proposition}
\begin{proof}
By determinant elimination, $C_{h+1}[t,s]$ is polynomial over
$C_h[t,s]$. Taking degrees in the new variables and intersecting
with $\T$ gives factorial closure. Thus irreducibles of $R_h$
remain irreducible, hence prime, at all later heights. Factoring
at finite height proves factoriality of $\T$.
The exchanges stabilize by Proposition~\ref{src:recursive}, since
each formula uses at most the next mark on its chain.

For each direction $x$, Theorem~\ref{src:seed} at sufficiently
large height gives $\T\subset L_\infty\cap L_{\infty,x}$.
Conversely, the initial Laurent expansion of an element of the
intersection involves finitely many coordinates. Choose $h$ so
that all of these outside $S_\infty$ are mutable. The exchange
divisibilities descend to this height, since adjoining Laurent
indeterminates preserves divisibility in the original ring and no
exchange is divisible by a variable. Thus the element belongs to
the upper bound at height $h$, which equals $R_h$.

Fix a finite set $I$ of directions and take as coefficient ring
$S_\infty[x_j^{\pm1}:j\notin I]$, with $j$ ranging over the eventually
mutable variables. Localization preserves irreducibility of the exchanges
in $I$ since none is divisible by a variable. The upper bound is
$L_\infty\cap\bigcap_{i\in I}L_{\infty,i}$, as normalization changes
the adjacent generators only by Laurent units in the other variables.
The LP starfish theorem \cite[Theorem~1.3]{Starfish} gives the assertion.
\end{proof}

\section{The multiplicity cone}\label{cones}

Let $\mathcal U$ and $\mathcal F$ index the mutable and frozen coordinates
of the seed $x$, and write $M=M_h=\Z^{\mathcal U\sqcup \mathcal F}$.

The degrees of the tags and the width-one marks form a basis of the grading lattice,
so every degree slice has dimension at most
$k(h-1)-\lfloor h/k\rfloor$.

We first realize every head in the localization
$\mathcal A_h=R_h[x_D^{-1}:D\in\mathcal F]$. The cone then singles
out the heads realizable without poles at the terminals.

\subsection{The order on the marks}\label{orders}
We identify a head $m$ with $x^m$, writing $\hd f=x^m$.
Translation invariance gives $\hd(fg)=\hd(f)\hd(g)$.
Call $x_j$ \emph{available} if some section of $\mathcal A_h$
has head $x_j^{-1}$. As the coordinates supply all nonnegative
exponents, availability of every coordinate suffices. Each terminal
is already a unit.

For $k=h=2$ recall $F=U_0U_1-t_1s_0W$ from
Example~\ref{src:two}. Since $F/(t_0s_1)$ is a mutated variable
and $t_1,s_0,W$ are terminals,
\[ \frac{F}{t_0s_1t_1s_0W}=-\frac{1}{t_0s_1}+\frac{U_0U_1}{t_0s_1t_1s_0W}\in\mathcal A_2 . \]
Giving priority to the larger exponent of $W$ selects $1/(t_0s_1)$.
Multiplication by $s_1$ or $t_0$ supplies the two reciprocal heads.

In general we compare marks lexicographically from larger to smaller
width, then compare the tags in a fixed order. To \emph{maximize}
at a position means to place the larger exponent first, and to
\emph{minimize} means to place the smaller one first. Below the first
trace, minimizing every mark selects a product of narrower minors in
the determinant identity \eqref{cond}. At a trace the opposite choice
selects a term of the trace relation, as in the example. In the
following widths two chains carry this relation through the induction.

We minimize all tags. For a trace $B=mk$ and width $w$, the local
index $a$ denotes the starting site
\[ -\lfloor B/2\rfloor+ \begin{cases}a & B\text{ even},\\ -a-w & B\text{ odd}.\end{cases} \]
For odd $B$, write $p=-\lfloor B/2\rfloor$. Reflection across the
antidiagonal followed by translation sends $[a,a+w]$ to
$[p-a-w,p-a]$ and interchanges $t_a$ with $s_{p-1-a}$.
It preserves the predecessor relation and the minors. It commutes
with $Z_m$ since shifting a starting site by $mk$ has no effect.
In calculations at $B$ we use these indices also at smaller widths. They
prescribe the order only at widths $B,\ldots,B+k-1$.

For $0\le u<k$ set
\[ c_u=-\lfloor u/2\rfloor,\qquad \mathcal S_u=\{c_u,c_u+(-1)^u\},\qquad I_u=[c_u,c_u+u]. \]
We take integer intervals before reducing modulo $k$. Use the
following comparisons.
\begin{enumerate}
\item At width $B$ omit the mark at $0$. Maximize the exponent at $1$
first, then at the unique site in $I_t\setminus I_{t-1}$ for each
$t=k-1,k-2,\ldots,2$, in that order.
\item At $B+1$ maximize all marks.
\item At $B+l$, $2\le l<k$, first maximize the two positions of
$\mathcal S_l$ in increasing order of their integer representatives, then
minimize all others.
\end{enumerate}
Within any group whose order is unspecified, use increasing residues. For
example, in period five the trace order is $1,-2,2,-1$.
At offsets two, three and four the respective first pairs
are $(-1,0),(-2,-1),(-2,-1)$. Decreasing the height simply removes the
widest marks from the order.

The \emph{centre} of the chain through a node $(i,w)$ in
global indices is $i+\lfloor w/2\rfloor\bmod k$,
unchanged by passing to the predecessor. All omissions have
centre zero. At width $w=B+u$, the starts $c_u$ and $c_u+(-1)^u$ have
centres $0$ and $(-1)^w$, respectively. We maximize the marks on both
chains from the first trace onwards.
At a trace of the same parity as $w$, the first mark in the order lies on the second chain.

With this order the calculation for the two tags extends to all
coordinates. We prove the following theorem in Section~\ref{negproof}.

\begin{theorem}\label{negative}
For every $h\ge1$ all coordinates are available in $\mathcal A_h$.
In particular $\mathcal A_h$ contains a section with head
$\prod_{j\in \mathcal U}x_j^{-1}$.
\end{theorem}

\subsection{From the terminal divisors to the facets}
By Lemma~\ref{src:star}, $\mathcal A_h$ is the upper bound over the
Laurent ring in the frozen variables. Choose $g\in\mathcal A_h$ with
$\hd g=x^a$ and $a_j<0$ on $\mathcal U$ by Theorem~\ref{negative}.
For $m\in M$ and $n$ large enough that $m-na\ge0$ on $\mathcal U$, we have
\[ g_m=x^{m-na}g^n\in\mathcal A_h,\qquad \hd g_m=x^m. \]

\smallskip
\noindent\emph{Smallest Newton polytopes.}
Write $\Newt f$ for the convex hull of the exponents of $f$.
By \cite[Theorem~2.1]{Theta}, among sections of $\mathcal A_h$ with
head $m$ there is one whose Newton polytope $Q_m$ is contained
in all the others. These \emph{smallest Newton polytopes} satisfy
\[ Q_{m+m'}\subseteq Q_m+Q_{m'},\qquad Q_{nm}=nQ_m\quad(n\ge1). \]
The theorem applies to the intersection of the initial and adjacent
Laurent rings for any translation-invariant total order.

To compute $Q_m$, allow support in $\Newt g_m$ with coefficient
one at $m$. Every other lattice point comes later, by clearing
denominators in a convex combination of support points.
The divisibilities of Lemma~\ref{src:star} give finite linear systems
over $\Q$ by Proposition~\ref{src:recursive}. Indeed, in a coefficient
$F_i^j c$ of $x_i^{-j}$, $j>0$, coordinate extrema add, bounding
the exponents of $c$. Delete a vertex other than $m$ and take
the hull of the remaining lattice points whenever solvability
persists. By minimality the final hull is $Q_m$.

\smallskip
\noindent\emph{Dual polytopes.}
Write $M^*=\operatorname{Hom}(M,\Z)$ with coordinate functionals
$e_j$, and use a subscript $\R$ for extension of scalars.
For $p\in M^*$ the relations for $Q_m$ make the minimum of $p$
on $Q_m$ superadditive in $m$ and homogeneous under positive integral
dilation. It takes integral values on all of $M$. Thus
\cite[Lemma~2.3]{Theta} gives a unique lattice polytope
$T(p)\subset M_\R^*$ such that
\begin{equation}\label{dual}
 \ell_p(m):=\min_{u\in Q_m}\langle u,p\rangle
       =\min_{v\in T(p)}\langle m,v\rangle\qquad(m\in M).
\end{equation}
The right side extends $\ell_p$ to $M_\R$. Its values on the
signed coordinate vectors bound a box containing $T(p)$, from
which the procedure of Proposition~\ref{prop:facets} recovers the vertices.

For a terminal $D$ write $T_D=T(e_D)$. A section realizing $Q_m$
attains the largest possible order of vanishing $\ell_{e_D}(m)$
at every terminal simultaneously, since shrinking a polytope can
only increase a minimum. Writing $\Vertices$ for the vertex set, we define the
\emph{multiplicity cone} by
\begin{equation}\label{ineq}
 \mathcal K_h=\{m\in M_\R:\langle m,v\rangle\ge0
       \text{ for all }D\in \mathcal F,\ v\in\Vertices(T_D)\}.
\end{equation}

\begin{proposition}\label{cone}
The heads of nonzero elements of $R_h$ are exactly $\mathcal K_h\cap M$.
The cone is pointed, has full dimension and has bounded degree slices.
The inequalities in \eqref{ineq} are precisely its primitive facet
inequalities.
\end{proposition}
\begin{proof}
A section of $\mathcal A_h$ belongs to $R_h$ precisely when its initial
Laurent expansion has no negative terminal exponents. This follows
from the frozen valuations of Lemma~\ref{src:star}. If $f\in R_h$ has head
$m$, then $Q_m\subseteq\Newt f$, so $m$ satisfies \eqref{ineq} by
\eqref{dual}. Conversely, for $m\in\mathcal K_h\cap M$, any section
realizing $Q_m$ is regular along every terminal divisor. Projecting to the
homogeneous component of degree $D_hm$ preserves its head.

Row reduction in each homogeneous component shows that its
dimension equals the number of distinct heads. For
$D_hm=(\lambda,\mu,\beta)$, the linear form
$\sum_i(\lambda_i+\mu_i)+\operatorname{ht}\beta$
is positive at every nonzero lattice point $m$ of the cone,
since only scalars have degree zero. By rationality it is
positive at every nonzero real point as well. Thus the cone
is pointed and its degree slices are bounded. It contains the
nonnegative orthant, since all seed variables belong to $R_h$.

For a monomial in $\mathcal A_h$ the smallest polytope
is a singleton. Apply \eqref{dual} to each terminal and its inverse
and to each mutable variable. Every point of $T_D$ agrees with $e_D$ on
the frozen coordinates and is nonnegative on the mutable ones. Applying
\eqref{dual} to the product of the mutable variables shows that $e_D\in
T_D$.
Every normal in \eqref{ineq} is primitive. Any expression of one as a
nonnegative combination of the others would have to be a convex
combination of vertices of the same $T_D$, by restriction to
$\mathcal F$. This contradicts extremality.
\end{proof}

\begin{example}\label{cone:two}
To complete the period-two calculation at height two,
expand in $t_0,s_1$ with coefficients in the five frozen variables of
Example~\ref{src:two}. The coefficient of $t_0^i s_1^j$ must be
divisible by $F^r$, where $F=U_0U_1-t_1s_0W$ and
$r=\max(0,-i,-j)$. The maximum arises because both mutations
test powers of the same polynomial. Since the order maximizes $W$,
$\hd F^r=(t_1s_0W)^r$. Allowing arbitrary frozen monomials as
multipliers gives the cone
\[ m_{U_0},m_{U_1}\ge0,\qquad m_{t_1},m_{s_0},m_W\ge\max(0,-m_{t_0},-m_{s_1}). \]
Fix $(\lambda,\mu,\beta)$ and let $w=m_W$. The root equations
force $m_{U_i}=\beta_i-w$. Reading the tags of the three marks,
we find
\[ m_{t_0}=\lambda_0-\beta_0,\quad m_{s_1}=\mu_1-\beta_1,\quad m_{t_1}=\lambda_1-\beta_1+w,\quad m_{s_0}=\mu_0-\beta_0+w. \]
Thus $w$ determines the whole head, and the inequalities reduce to
\[ \max(0,\beta_0-\lambda_0,\beta_1-\mu_1) +\max(0,\beta_1-\lambda_1,\beta_0-\mu_0) \le w\le\min(\beta_0,\beta_1). \]
If $H(\beta)\le2$, the number of integers in this interval
is the affine multiplicity. For $\lambda=\mu=\rho$ and
$\beta=\delta$, the interval is $[0,1]$. The integer $0$
corresponds to $U_0U_1$, already present at height one, and
$1$ to $t_1s_0W$, which first appears at height two.

A nonempty real slice need not contain a lattice point.
For $\lambda=\mu=(1,0)$ and $\beta=\delta$, the interval
requires $2\le w\le1$, so the multiplicity is zero.
At height three the monomial $t_0s_0X_{1,3}$ has twice the
prescribed degree. Half its exponent vector belongs to the real
slice, which still has no lattice point by Theorem~\ref{main:B}.
\end{example}

\subsection{Computing the inequalities}

For a terminal $D$ and $u\in\Z^{\mathcal U}$, extended by zero at
the terminals, write
\[ \tau_D(u)=\max_{v\in T_D}\langle u,v\rangle=-\ell_{e_D}(-u). \]
By \eqref{dual} this is the least pole order along $D$ among sections
with head $-u$. We specialize \cite[Proposition~2.4]{Theta} by testing
only vertices of successive outer approximations to $T_D$.
For $m\in M$ write $\mathcal P_m=\Newt g_m$.

\begin{proposition}\label{prop:facets}
The following finite procedure computes every $T_D$.
\begin{enumerate}
\item To compute $\tau_D(u)$, consider a Laurent polynomial supported on
$\mathcal P_{-u}\cap M$. Fix the coefficient at $-u$ to be one and
regard the others as unknowns. Impose the exchange divisibilities of
Lemma~\ref{src:star}
and set to zero the coefficients with $D$-exponent less
than $-r$. The least $r\in\N$ for which these linear
equations have a solution is $\tau_D(u)$.
\item Start with the lattice points of the box
\[ e_D+\prod_{i\in\mathcal U}[0,b_i], \qquad b_i=-\min_{a\in \mathcal P_{-\epsilon_i}}a_D , \]
where $\epsilon_i$ is the $i$-th lattice vector and the
product is in the mutable coordinates. Choose any untested
vertex $v$ of the convex hull of the remaining points and
an integral $u$ for which $v$ uniquely maximizes
$\langle u,-\rangle$. Delete all points $w$ with
$\langle u,w\rangle>\tau_D(u)$. Repeat until all vertices
are tested. They give exactly the primitive normals over $D$.
\end{enumerate}
\end{proposition}

\begin{proof}
Every lattice point of $\mathcal P_{-u}$ other than $-u$ is later
in the order, by convexity of the lexicographic positive cone.
A section realizing $Q_{-u}$ attains the least pole order
$\tau_D(u)$ and is supported in $\mathcal P_{-u}$.
We need only test $r$ up to the pole order of
$g_{-u}$.

In particular $b_i\ge\tau_D(\epsilon_i)$, so the initial
box contains every vertex of $T_D$. No lattice point of
$T_D$ is deleted. A tested vertex that survives uniquely
maximizes the functional also on $T_D$, since the two
maxima agree. Each test therefore shrinks the finite set
or confirms a vertex. Once all remaining vertices are
confirmed, their hull equals $T_D$.
\end{proof}

To obtain $g$ one can either follow Section~\ref{negproof}
or use the same linear equations without the terminal bound.
Prescribe the head $\prod_{i\in\mathcal U}x_i^{-1}$ and
enlarge the box of allowed later exponents until a solution
exists. Theorem~\ref{negative} guarantees termination.
Once the facets have been computed, varying the tensor
product changes only the degree equations.

\subsection{The toric degeneration}

\begin{proof}[Proof of Theorem~\ref{main:A} and the height assertions of Theorem~\ref{main:B}]
By Lemma~\ref{rep:ufd}, Theorem~\ref{src:seed} and Proposition~\ref{src:tower}
it remains to prove finite generation in Theorem~\ref{main:A}.
Taking heads identifies the associated graded algebra with
$\C[\mathcal K_h\cap M]$. Choose homogeneous monic lifts of a finite
Hilbert basis, which exists by Gordan's lemma. Successively cancelling
heads with products of lifts terminates by finiteness in each degree.
Thus the lifts generate $R_h$.

Apply the same subtraction to lift a finite set of binomial generators of
the toric ideal. Choose an integral weight on $M$ giving the common head
of each binomial strictly greater weight than all its correction terms.
Only finitely many lexicographic comparisons are involved. Adding a large
multiple of the positive degree function in the proof of
Proposition~\ref{cone} makes all generator weights positive and preserves
these comparisons by homogeneity. The initial ideal of relations among
the lifts now contains the toric ideal. Both quotients have the Hilbert
function of $R_h$ for this degree function, by Proposition~\ref{cone}
and \cite[Proposition~3.1(c)]{BC}. Thus the ideals coincide. Weight
homogenization gives a flat family with special fibre
$\operatorname{Spec}\C[\mathcal K_h\cap M]$ by \cite[Proposition~2.4]{BC}.

Extension by zero preserves heads since the orders restrict. By
rationality the cones are nested. At $h\ge H(\beta)$ the component
stabilizes by Proposition~\ref{rep:cutoff}, so the inclusion of finite
sets of lattice points becomes a bijection.
\end{proof}

\subsection{A basis compatible with height}

The counting formula uses only the heads in each degree. To compare
different orders, we need to know which vertices of a Newton polytope
can become heads. We therefore choose basis elements with the smallest
possible Newton polytopes and show that these choices are compatible
as the height increases.

For a real weight $p\in M_\R^*$ the \emph{Gauss valuation}
$\nu_p(f)$ of a nonzero Laurent polynomial is the minimum of $p$
on its Newton polytope. We say that $p$ \emph{selects} a point if
it attains its minimum uniquely there. A basis is \emph{valuatively
independent} if the valuation of every nonzero linear combination
is the minimum of the valuations of its nonzero summands for every $p$.

\begin{proposition}\label{prop:stable}
There is a homogeneous basis $b_m$ of $\T$, indexed by
$\bigcup_h(\mathcal K_h\cap M_h)$, with the following properties.
\begin{enumerate}
\item The elements $b_m$ with $m\in\mathcal K_h\cap M_h$ form a basis of
$R_h$. Each has head $m$, leading coefficient one and Newton polytope
$Q_m$. At fixed height, multiplication by a terminal
translates the labels by its exponent vector.
\item In every reachable seed the basis of $R_h$ is valuatively
independent. Thus in the initial seed, for distinct labels and $c_m\ne0$,
\[ \Newt\left(\sum_m c_m b_m\right)=\operatorname{conv}\bigcup_m Q_m . \]
In every seed and every translation-invariant total order the basis
elements have distinct heads and the smallest Newton polytopes for
those heads. Every Laurent monomial in that seed belonging to $R_h$
is a scalar multiple of a basis element.
\end{enumerate}
\end{proposition}
\begin{proof}
Projecting a section realizing $Q_m$ to the degree of its head
can only shrink the polytope. By minimality the whole polytope
lies in that degree. For $m\in\mathcal K_h\cap M$, all sections
of $\mathcal A_h$ supported in $Q_m$ are regular by \eqref{dual}.
Row reduction singles out a unique section $b_m$ in this space with
coefficient one at $m$ and zero at every other head occurring in the
space. Since each terminal is a unit in $\mathcal A_h$, multiplication by
it shifts $Q_m$ by the corresponding unit vector and carries the space of
sections onto that for the translated polytope. Distinct heads and
Proposition~\ref{cone} prove the basis assertion.

At height $h'>h$ the smallest polytope for $m$ still lies in
$\Newt b_m=Q_m$. A section realizing it has nonnegative terminal
exponents at height $h'$ and uses only coordinates of height at
most $h$. It thus belongs to $R_{h'}\cap\operatorname{Frac}(C_h[t,s])
=R_h$, since $C_{h'}[t,s]$ is a polynomial extension of $C_h[t,s]$.
This proves equality of the polytopes and of the spaces used for
normalization.

By \eqref{dual} each $Q_m$ for a regular head is also smallest
in $R_h$. Thus \cite[Theorem~2.1]{Theta} with polynomial frozen
variables gives valuative independence in all reachable seeds.
Taking minima in all directions gives the convex hull formula in
each chart. For a monomial the hull is a point, so there can be
only one summand \cite[Corollary~2.2]{Theta}.

If two basis elements had the same head in a new order, cancelling it
would leave its exponent in the Newton polytope of the difference by
the convex hull formula. This is impossible since all remaining terms
come later. Hence each sum has the head of a unique summand and its
polytope contains that summand's polytope. This proves minimality.
\end{proof}

\smallskip
\noindent\emph{Changing the order.}
To prove Schur positivity we will change the order in a fixed seed.
The new head of $b_m$ is the least vertex of $Q_m$ in the new order.

\begin{samepage}
\begin{proposition}\label{prop:transition}
Let $\prec'$ be a translation-invariant total order and suppose that
$g'\in\mathcal A_h$ has $\prec'$-head $a'$ negative in every mutable
coordinate. Sending $m$ to the $\prec'$-least vertex of $Q_m$
extends to a degree-preserving piecewise unimodular homeomorphism
$\Psi\colon M_\R\to M_\R$ carrying $\mathcal K_h$ onto the cone for
$\prec'$. It is computable from the seed, $\Newt g'$ and $a'$.
\end{proposition}
\end{samepage}
\begin{proof}
We apply \cite[Theorem~2.1]{Theta} to the intersection of Laurent
rings defining $\mathcal A_h$, with every terminal inverted.
The construction of $g_m$, applied to $g$ and $g'$ in their
respective orders, realizes every $m\in M$ as a head in both orders.
A common terminal monomial brings any finite family of localized
sections into $R_h$ and translates their Newton polytopes by the
same vector. Thus the convex hull argument of
Proposition~\ref{prop:stable} gives a bijection $\Psi$ of $M$
with $Q_m=Q'_{\Psi(m)}$, where the prime denotes the new order.
Projection to the degree of the head shows that every point of
$Q_m$ has degree $D_hm$.

The weights selecting $a'$ on $\Newt g'$ form a nonempty
open cone. They select $n$ on every $Q'_n$,
since $Q'_n\subseteq\Newt(x^{n-ra'}(g')^r)$ for large $r$.
The cone contains a lattice basis $p_1,\ldots,p_s$ of $M^*$.
Indeed, complete a primitive interior vector to a basis and
add large multiples of it to the other vectors. Thus
\[ \langle\Psi(m),p_j\rangle=\ell_{p_j}(m)=\min_{v\in T(p_j)}\langle m,v\rangle . \]
These formulas extend $\Psi$ to a continuous map that is integral
linear on each cone of a finite rational fan. Reversing the orders
gives a map $\Xi$. Both compositions are the identity on $M$,
hence on rational points by homogeneity and everywhere by continuity.
The same argument extends the identities for degrees and terminal
minima. The latter identify the two multiplicity cones by \eqref{ineq}.

Let $A$ represent $\Psi$ on a cone of linearity. We subdivide this
cone by the inverse images under $A$ of the cones of linearity of
$\Xi$. On each full-dimensional piece, if $B$ represents $\Xi$
on its image, then $BA=I$. Both matrices are integral, so
$\det A=\pm1$.
\end{proof}

\smallskip
\noindent\emph{Changing the seed.}
For a reachable seed $y$, let the columns of $A_y$ be the
heads of the $y_j$ in the width order on $x$, written as exponents.
We write $\Newt_y$ for Newton polytopes in $y$.

\begin{proposition}\label{prop:allseeds}
The matrix $A_y$ is unimodular. Ordering $y$-exponents by
their images under $A_y$ gives the cone $A_y^{-1}\mathcal K_h$
and degree map $D_hA_y$.
We can choose a section $P\in R_h$ and a frozen monomial $x^z$
so that, in every reachable seed $y$, a weight selects
$A_y^{-1}m$ on $\Newt_y b_m$ for every $m\in\mathcal K_h\cap M$
if and only if it selects $z$ on $\Newt_y P$.
The open cone of such weights is $A_y^{\mathsf t}\mathcal W$,
where $\mathcal W$ is the corresponding cone in $x$.
\end{proposition}
\begin{proof}
Extend heads to quotients by subtraction. Initially $A_x=I$.
While the columns form a lattice basis, distinct Laurent monomials
$y^u$ have distinct heads $A_yu$ in $x$, so the least one
cannot cancel. Mutation at $i$ replaces column $i$ by its negative
plus the least $A_yu$ over the terms $y^u$ of the normalized
exchange polynomial. Since $u_i=0$, this preserves unimodularity.
The formulas for the cone and degrees follow.

Let $x^{-a}$ be the product of the mutable variables. By
Theorem~\ref{negative} we can clear terminal poles to obtain
$a+z\in\mathcal K_h$ with $x^z$ a frozen monomial.
Set $P=x^{-a}b_{a+z}$. Let $\mathcal W$ be the nonempty open
cone of weights selecting $z$ on $\Newt P$, equivalently $a$
on $Q_a=Q_{a+z}-z$. Taking $g=x^{-z}b_{a+z}$ in the construction
of $g_m$ gives $Q_m\subseteq m-na+nQ_a$ for large $n$.
Thus these weights select $m$ on every $Q_m$.

By the Laurent phenomenon \cite{LP} each $y_j$ belongs to $R_h$,
so it is a scalar multiple of a basis element by
Proposition~\ref{prop:stable}. Thus for $w\in\mathcal W$
its valuation is $(A_y^{\mathsf t}w)_j$. By the mutation rule
for Gauss valuations \cite[Lemma~1.6]{Theta},
\[ \min_{u\in\Newt_y b_m}\langle u,A_y^{\mathsf t}w\rangle=\langle m,w\rangle\qquad(w\in\mathcal W). \]
Since $\mathcal W$ is open, perturbing $w$ in both directions
gives $A_yu=m$ for every minimizer.

The factors of $P$ are basis elements up to scalars, and their
heads in $y$ sum to $A_y^{-1}z=z$. Since Newton polytopes add
under multiplication, a weight $w'$ selects $z$ on $\Newt_y P$
exactly when it selects these heads on all factors. In that case
we know its valuation on every $x_i$, since each is frozen or a
factor of $P$. In $x$ the valuation thus has weight
$w=A_y^{-\mathsf t}w'$. The minimum on $\Newt P$ equals
$\langle z,w'\rangle=\langle z,w\rangle$. Again this holds on
an open set, so $w\in\mathcal W$.
\end{proof}

For $k=h=2$, Example~\ref{src:two} gives $P=t_1s_0W-U_0U_1$.
Preferring $t_1s_0W$ to $U_0U_1$ suffices in every degree.

\section{Reciprocal heads at every height}\label{negproof}

We prove Theorem~\ref{negative} by induction. When a chain acquires
a new mark, its former terminal $x$ becomes mutable. Thus
$R_{h-1}\subset R_h$ need not give $\mathcal A_{h-1}\subset\mathcal A_h$.
If a section with head $1/y$ used $x^r$ in its denominator,
clearing it leaves the head $x^r/y$, since the order restricts.
Multiplying by the $r$-th power of a section with head $1/x$
restores $1/y$. This works for all former terminals at
once, so we need only prove availability of newly mutable variables.

More generally, from a head $M/P$ with $M$ a product of available
coordinates we obtain $1/P$ by cancelling the factors of $M$.
If $P$ is a product of coordinates, multiplying by all but one
of its factors proves availability of that factor.

Below the first trace, condensation expresses a minor as a quotient
whose denominator is the preceding mark, or a pair of tags at
width two. At a trace $B=mk$, the omission of a node interrupts
one chain. The determinant equation relates all the chains
at that width. We use it first at height $B$, then show how to
recover the same relation among leading terms when its denominators
are no longer units. A bracket lets us carry the calculation to
larger widths by extending a corner one site at a time. Between
traces only two positions at each width beyond $B+1$ require
these repeated extensions.

\subsection{Condensation and the trace relation}
Write $\widehat X_{a,n}$ for $t_{L(a,n)}s_{J(a,n)}M_{a,n}$
restricted to $N_h$. We call a mark \emph{ordinary} if its
definition uses no scalar derivatives, so it equals $\widehat X_{a,n}$.
A consecutive minor of size $s$ with first row $a$ and last
column $a+n$ uses the
tags $t_{a+s-1}s_{a+n-s}$. Write $H_{a,n}$ for the
tagged minor with the same corner as $\widehat X_{a,n}$ and
one more row and column for even $n$, one fewer for odd $n$.
Both tagged minors are sections by the tag calculation in
Proposition~\ref{src:triangle}. For the initial cases set
$\widehat X_{a,0}=t_{a-1}s_a,\ H_{a,0}=t_as_{a-1}$ and
$H_{a,1}=t_{a-1}s_{a+1}$. The Desnanot--Jacobi identity gives
\begin{equation}\label{cond}
 H_{a,n}\widehat X_{a+1,n-2}+\widehat X_{a,n}H_{a+1,n-2}
       =\widehat X_{a,n-1}\widehat X_{a+1,n-1}.
\end{equation}
For even $n\ge2$ apply it to $H_{a,n}$, and for odd
$n\ge3$ to $\widehat X_{a,n}$. Below the first trace
all marks are ordinary. When we solve for $H_{a,n}$, minimizing the
exponent at width $n$ selects the term with numerator $\widehat
X_{a,n-1}\widehat X_{a+1,n-1}$. Both factors are terminals at height $n$,
so the predecessor is available. At $n=2$ this recovers both factors of
$t_as_{a+1}$. Height one has no mutable variables.

At a trace $B=mk$ we use the local indices of Section~\ref{orders}.
Let $D_a$ be the previous mark on the chain of $(a,B)$, or the product
of its two tags if there is no earlier mark. Write
\[ Q_a=X_{a,B-1}\quad(a\in S),\qquad A_a=X_{a,B}\quad(a\ne0). \]
At the omitted site define $A_0$ by the
same minor formula, differentiating only for earlier omissions.
Before eliminating the trace each $A_a$ is linear in the corner
entry at $(a,B)$, with coefficient $\pm D_a$ and remaining terms
of smaller width. The determinant equation gives
\begin{equation}\label{relations}
 A_0/D_0=f+\sum_{a\ne0}\epsilon_a V_a,\qquad
 V_a=A_a/D_a,\quad \epsilon_a\in\{1,-1\},
\end{equation}
where $f$ uses only lower widths. At height $B$ the
elements $D_0$ and $A_a$ for $a\ne0$ are units.
Fix $a\ne0$ and let $P$ be the product of the $D_b$ preceding $a$ in
the trace order. The section
\[ P A_0/D_0-\sum_{b\text{ preceding }a}\epsilon_b (P/D_b)A_b \]
has head $PV_a$. Each $D_b$ in the sum divides $P$, so only $D_0$
needs to be inverted. By induction in the trace order every factor of $P$
is available. Cancelling $P$ and the unit $A_a$ in the head leaves
$1/D_a$. In period two
the omitted chain is empty and $D_0$ is always the product of two
frozen tags. At $B=2$ the argument recovers the other two tags.

For example, take $k=B=3$ in local indices. Here $D_b=X_{b+1,1}$,
and expansion of a two-by-two determinant gives
\[ \frac{A_b}{D_b}=\frac{a_{b,2}a_{b+1,2}}{a_{b+1,1}}-a_{b,3}. \]
The sum of the three quotients involves only smaller widths. The
trace order is $1,2$, so the head of $A_0/D_0$ is $A_1/D_1$.
To expose the next term, multiply by $D_1$ and add $A_1$.
The head of $D_1 A_0/D_0+A_1$ is then $D_1 A_2/D_2$.
We may divide by $A_2$ and cancel $D_1$ using the first
calculation. This proves availability of $D_2$. At height five
all three denominators $D_0,A_1,A_2$ used in this argument have
ceased to be units. We return to this example at the end of the
section.

\subsection{A bracket for the two filtrations}

At height $B+1$ the former terminals are the marks of width
$B-1$. To realize their reciprocals as heads we need an entry of
width $B+1$ with a known coefficient. Extending the corner of a trace
minor by one site produces such an entry, but can violate a right
filtration bound. We pair two sections so that the offending terms cancel.

We use local indices, interchanging the two families of tags under
reflection. For a homogeneous section
$P=t^\lambda s^\mu p$ of root degree $\beta$, write
$\nu_i(P)=\lambda_i+\mu_i-\beta(\alpha_i^\vee)$.
These are the Dynkin labels of $\lambda+\mu-\beta$.

For a tagged consecutive minor $P$ with first row $a$ and last column $a+n$, we have
\[ \nu_i(P)=\delta_{i,a-1}+\delta_{i,a+n}. \]
The Cartan pairings of the intervals on the diagonal telescope. The terms at
the last row and just before the first
column cancel the two tag contributions. Scalar derivatives remove
multiples of $\delta$, so the formula holds for every mark as
well. At a trace, the labels of both $A_a$ and $D_a$ are
one at $a-1,a$ and zero elsewhere.

Work first in the full periodic matrix, with $e_{u,v}$ the matrix
units. Write $E_i=\sum_{j\equiv i}e_{j,j+1}$,
$h_i=[E_i,E_i^{\top}]$ and $u_i=a_{i,1}$.
Define a derivation $\mathcal D_i$ on the entries and an operator
on matrix polynomials by
\[ \mathcal D_i g=gE_i^{\top}-E_i^{\top} g-u_i h_i g,\qquad T_i^\lambda p=\mathcal D_i p+\lambda_i u_i p . \]
The expression for $\mathcal D_i g$ vanishes on and below
the diagonal. By cyclicity of the loop trace,
$\tr(g^{-1}\mathcal D_i g)=0$, so the derivation preserves
the determinant-one condition. The derivation raises root degree by
$\alpha_i$ and acts before truncation. It can extend an interval by one
site to the right if the final column is $i$, or to the left if the
initial row is $i+1$. The other terms
involve only the entry itself and $u_i$.

\begin{lemma}\label{bracket}
Let $P=t^\lambda s^\mu p$ and $Q=t^{\lambda'}s^{\mu'}q$
be homogeneous sections of $\T$. The bracket
\[ [P,Q]_i=t^{\lambda+\lambda'}s^{\mu+\mu'} \bigl(\nu_i(Q)(T_i^\lambda p)q-\nu_i(P)p(T_i^{\lambda'}q)\bigr) \]
belongs to $t^{\lambda+\lambda'}s^{\mu+\mu'}F_{\lambda+\lambda',\mu+\mu'}C$.
\end{lemma}
\begin{proof}
For Cartan entries $a_{ij}^{\rm C}=\alpha_j(\alpha_i^\vee)$,
differentiate the matrix formula using $D_j^L g=E_jg$ and
$D_j^R g=gE_j$. Since $[E_j,E_i^{\top}]=\delta_{ij}h_i$, we get
\[ [D_j^L,T_i^\lambda]=\delta_{ij}\lambda_i-a_{ij}^{\rm C}u_i D_j^L, \qquad [D_j^R,T_i^\lambda]p= \delta_{ij}(\lambda_i-\beta(\alpha_i^\vee))p . \]
For the second formula the derivation part of the commutator on $g$
is $\delta_{ij}(g h_i-h_i g)$. Using $D_j^Lu_i=\delta_{ij}$ and
$a_{ii}^{\rm C}=2$, we find
\[ [(D_j^L)^r,T_i^\lambda]=-r a_{ij}^{\rm C}u_i(D_j^L)^r+\delta_{ij}r(\lambda_i-r+1)(D_j^L)^{r-1}. \]
At $r=\lambda_j+1$ both terms annihilate $p$. On the right only the
bound at $i$ can change. Each application of $D_i^R$ lowers
$\beta(\alpha_i^\vee)$ by two. Summing the second commutator over
$m+1$ positions, with $m=\mu_i$, gives
\[ (D_i^R)^{m+1}T_i^\lambda p=(m+1)\nu_i(P)(D_i^R)^mp,\qquad (D_i^R)^{m+2}T_i^\lambda p=0. \]
The two terms after $m+\mu'_i+1$ right derivatives of the bracket
therefore cancel by the Leibniz rule.
\end{proof}

At $B+1$ write $Y_a=X_{a,B+1}$. For $z\in\{a,a+1\}$
the only term of $[A_z,D_z]_a$ involving this new width is,
up to sign,
\begin{equation}\label{firstinc}
                       Y_a D_z^2/Q_{a+1}.
\end{equation}
Indeed $\nu_a(D_z)=1$, and only the corner of $A_z$ reaches
width $B+1$. It extends to the right for $z=a$ and to the left
for $z=a+1$. Its coefficient is $\pm D_z$, and solving for the
new entry divides by $Q_{a+1}$. We work before eliminating $a_{0,B}$,
including in period two. At height $B+1$ the trace argument still supplies
the head $1/D_z$, since $D_0$ and the $A_b$ with $b\ne0$ remain
terminal. Maximizing $Y_a$ selects \eqref{firstinc} as the head of the
bracket. Dividing by the unit $Y_a$ and cancelling $D_z^2$ in the head
leaves $1/Q_{a+1}$. This proves Theorem~\ref{negative} for
$k=2$.

\subsection{The two chains through a trace}
Assume $k\ge3$. Starting at height $B+2$, neither $D_0$ nor
$A_1$ is a unit. The first cancellation in the trace argument
used both divisions. It compared $A_0/D_0$ with
$V_1=A_1/D_1$. We shall construct two sections with leading parts
$A_0/D_0$ and $1/V_1$ by dividing only by the current terminals.
Their product will have constant leading term up to sign. Subtracting
this constant will expose the remaining terms of the trace relation.

The relevant chains have centres $0$ and $(-1)^B$. On the first
we undo the differentiation at the omission, and on the second we
apply the same derivative once more than in the definition of the mark.

For $d\ge1$ with $2d<k$ write
$W^{(0)}_d=X_{-d,B+2d}$, $W^{(1)}_d=X_{1-d,B+2d}$.
Let $L_d^*$ be the tagged minor defining $W^{(0)}_d$ with the derivative
$Z_{B/k}$ omitted, and $K_d^*$ the one defining $W^{(1)}_d$
with this derivative added. We take the derivatives before restricting to
$N_h$. Both numerators are sections, since the scalar derivatives
commute with the simple root actions and preserve both degree bounds.
Both marks are terminal at height $B+2d$ and also at height
$B+2d+1$ if $2d+1<k$. The \emph{leading part above $B$} is
the sum of all terms whose exponents agree with the head at every
width greater than $B$. Write $\longmapsto$ for passage to this
sum. Up to signs we have
\begin{equation}\label{travel}
             L_d^*/W^{(0)}_d\ \longmapsto\ A_0/D_0,\qquad
             K_d^*/W^{(1)}_d\ \longmapsto\ 1/V_1 .
\end{equation}
Expand numerator and denominator in their common corner of width $B+2d$.
Every term in which a derivative hits this corner uses only narrower
entries. Solving for the corner in the denominator and substituting in
the numerator gives a quotient of corner coefficients plus terms of
exponent $-1$ in the denominator mark. We maximize that exponent, so
the comparison continues with the quotient of coefficients, one step
down the chain. Iteration ends at $A_0/D_0$ on the first chain and
at $\pm D_1/A_1$ on the second, since $Z_{B/k}A_1=\pm D_1$
before restriction. In particular \eqref{relations} shows that
$A_0/D_0\ne0$, since the $A_a$ for $a\ne0$ are independent
over the field of narrower marks and tags.

\subsection{Between consecutive traces}
Let
$n=B+l,\ 2\le l<k$, and set
\[ j=c_{l-1},\quad i=j-1,\quad W_a=X_{a,n},\quad T_a=X_{a,n-1}. \]
We maximize the marks at the two starting sites in $\mathcal S_l$, first $i$, then $j$.
Let $P_a$ denote the preceding mark on the chain of $W_a$, so
$P_a=X_{a+1,n-2}$ unless that site is omitted, in which case
$P_a=D_0$. We must recover the heads $1/P_a$.

For a minimized position, condensation again supplies the required
head. At $i,j$ our order selects the term containing the corner of
width $n$ instead. Suppose we extend the
corner of $Y_i$ to the right until it becomes the corner of $W_i$.
Its original coefficient is $\pm Q_{i+1}$, and solving for the new
entry divides by $P_i$. Thus the head will contain $Q_{i+1}/P_i$.
Extending $Y_{j+l-1}$ to the left similarly introduces $Q_{j+l}/P_j$.

To cancel the two numerators we first recover the heads $1/Q_{i+1}$
and $1/Q_{j+l}$. By \eqref{firstinc} this
requires $1/D_i$ and $1/D_{j+l}$. The two quotients constructed
above let us repeat just enough of the calculation at height $B$
to recover these heads.

\paragraph{Minimized positions.}
For $a\notin\mathcal S_l$ the four marks $W_a,P_a,T_a,T_{a+1}$ are
ordinary. Indeed $\mathcal S_l+1=\mathcal S_{l-2}$ and
$\mathcal S_l=\{c_{l-1}-1,c_{l-1}\}$, so none of these positions
has centre zero. Since we minimize $W_a$, equation~\eqref{cond} implies
$\hd H_{a,n}=T_aT_{a+1}/P_a$. The numerator factors
are terminals, so $P_a$ is available.

\paragraph{Recovering the two corner coefficients.}
For any $a\notin I_{l-1}$ we claim that $A_a,Y_{a-1},Y_a$
are available. Starting at width $B+l-1$, where all marks are
units, descend through $B+u$ at starts $[a-u,a]$ for
$u=l-2,\ldots,0$. These starts avoid $\mathcal S_u$, since
$\mathcal S_u+[0,u]=I_{u+1}\subseteq I_{l-1}$. Each has an ordinary
minimized successor two widths higher, as $\mathcal S_{u+2}+1=\mathcal S_u$.
By the minimized case just proved, both neighbours of this
successor are ordinary. Their starts at width $B+u+1$ lie
in $[a-u-1,a]$, so they are already available. We can therefore cancel
both neighbours in the head from \eqref{cond}. This proves the claim by
descent.

Let $d=\lfloor l/2\rfloor$. Denote the two quotients in
\eqref{travel} by $L,K$, changing their signs so that their
leading parts are $A_0/D_0$ and $1/V_1$, respectively.
By \eqref{relations}, the leading part of $LK-\epsilon_1$ above $B$ is
\[ \frac{1}{V_1}\left(f+\sum_{a\ne0,1}\epsilon_a V_a\right). \]
The starts outside $I_{l-1}$ come first in this sum.
For such a start $a$ let $P$ be the product of the
$D_b$ for preceding starts in the sum. Then
\[ P(LK-\epsilon_1)-K\sum_{b\text{ preceding }a}\epsilon_b(P/D_b)A_b \]
has head $PV_a/V_1$. Each subtraction removes the entire summand indexed
by $b$ from the leading part above $B$. Multiplying by $L$ cancels
$1/V_1$ in the head. Since $A_a$ is available by the preceding paragraph
and the factors of $P$ are available by induction in the trace order, this
leaves $1/D_a$ after cancellation.

In particular $i$ and $j+l$ lie outside $I_{l-1}$, even if
they coincide modulo $k$. Apply \eqref{firstinc} to $Y_i$
with $z=i$, and to $Y_{j+l-1}$ with $z=j+l$. Cancelling the numerator
factors proves that $Q_{i+1}$ and $Q_{j+l}$ are available.

\paragraph{The two maximized positions.}
We extend the two corners using Lemma~\ref{bracket}.
At each step we choose a second
section $B_a$ for the bracket. Its label at $a$ must be nonzero
so that the desired corner survives. Its own entries must also be
controlled, since a second corner reaching width $n$ could change
the head. This explains the exceptional choice $P_i$ at the first
step to the left.

Let $a_0=j+l-2$. Starting with the section in the first column,
apply $P\mapsto[P,B_a]_a$ for the indices in the indicated order.
The product in each row ranges over these indices.
\[
\begin{array}{cccc}
\toprule
 \text{initial section}&\text{indices }a&B_a&\text{head}\\
\midrule
 Y_i&i+1,\ldots,i+l-1&T_{a+1}
            & W_i Q_{i+1}\prod_a B_a/P_i\\[4pt]
 Y_{j+l-1}&a_0,\ldots,j&
 \begin{cases}P_i&a=a_0,\\ T_{a-l+1}&a<a_0\end{cases}
            & W_j Q_{j+l}\prod_a B_a/P_j\\
\bottomrule
\end{array}
\]

We track entries before eliminating any trace. Lift row and column
indices to integers and associate to each entry its interval $[r,c]$.
At step $a$ it can grow on the right only if $c\equiv a$ and on the
left only if $r-1\equiv a$ modulo $k$. These tests also bound all
entries inside a larger interval. To leave it, an entry must first
cross one of its ends. Scalar derivatives only shorten intervals.

Only the corner of an initial minor can grow from width $B+1$ to
$n$ in $l-1$ steps, and it must grow at every step. In the first
sequence it must grow to the right, since $i-1$ never occurs.
The entries of $T_{a+1}$ lie in $[a+1,a+n]$. The indices from
$a$ onwards include neither $a-1$ nor $a+n\equiv a+l$.
Thus every entry arising from this minor stays in $[a,a+n]$.
One of width $n$ would start at $a\ne i$.

In the second sequence the initial corner must grow to the left.
The entries of $T_{a-l+1}$ lie in $[a-l+1,a+B]$ and stay in
$[a-l+1,a+B+1]$, since neither $a-l$ nor $a+1$ remains.
For $a<a_0$ a width-$n$ entry would start between $j-l+1$
and $j-2$, avoiding both $i$ and $j$ modulo $k$.
At $a_0$ the start would be $i$, so we use $P_i$ instead.
For $l>2$ its entries lie in $[j,j+n-2]$ and stay in
$[j,j+n-1]$. For $l=2$ we use $D_0$ of width $B-2$
with only one bracket to take.

No simple entry introduced by a bracket can reach width $n$.
The unique sequence of extensions of the initial corner therefore
gives coefficient $\pm Q_{i+1}\prod_a B_a$ or
$\pm Q_{j+l}\prod_a B_a$, respectively. Indeed $\nu_a(B_a)=1$
by the formula for the Dynkin labels. For $P_i$ with $l>2$
the labels are at $j-1$ and $j+n-2\equiv a_0$, distinct since
$l<k$, and for $l=2$ we have $\nu_0(D_0)=1$.
These products remain nonzero after trace elimination, which uses
only widths below $n$. Solving for the new corner divides the
coefficient by $P_i$ or $P_j$. No other entry of width $n$
involves that mark in the triangular inverse. Since $W_i$ comes
first and is absent from the second sequence, the heads are as claimed.

All $T_a$ and $W_a$ are units. Cancelling $Q_{i+1}$ in the first
head makes $P_i$ available. We can then cancel both $P_i$ and
$Q_{j+l}$ in the second head, leaving $1/P_j$. This proves
Theorem~\ref{negative}.\hfill$\square$

\begin{example}
Take $k=B=3$ and $n=5$. In local indices $i=-1\equiv2$
and $j=0$. The predecessors of $W_2,W_0,W_1$ are
$D_0,A_1,A_2$, respectively. Condensation at the minimized
start $1$ gives $Y_1Y_2/A_2$ as a head. The two quotients in
\eqref{travel} have heads $V_1$ and $1/V_1$. After normalizing the signs
we subtract $\epsilon_1$ from their product. The resulting head
$V_2/V_1$ makes $D_2$ available. Now
$[A_2,D_2]_2$ and $[A_2,D_2]_1$ have heads
$Y_2D_2^2/Q_0$ and $Y_1D_2^2/Q_2$. The final two brackets give
\[ \hd[Y_2,Y_1]_0=W_2 Q_0 Y_1/D_0,\qquad \hd[Y_1,D_0]_0=W_0 Q_2 D_0/A_1. \]
Using $D_0$ in the second bracket excludes $W_2$, which precedes
$W_0$ in the order. We obtain $1/D_0$ first and then $1/A_1$.
\end{example}

\section{Lower ideals and energy truncations}\label{sec:energy}

A height bound treats all roots of a given height alike. Fixing
$\beta$ often permits a smaller quotient. For instance, when
$k=3$ the only interval of length four with content at most
$\delta+\alpha_2$ starts at $2$.

For a finite lower ideal $\Omega$, possibly empty, $R_\Omega$
consists of sections factoring through the enveloping algebra of
$\frakn_-/\bigoplus_{\xi>0,\ \xi\notin\Omega}\mathfrak g_{-\xi}$,
where $\mathfrak g_{-\xi}$ is the root space of weight $-\xi$.
We keep the matrix entries with interval content in $\Omega$.
This projection realizes the quotient since the exponential and
logarithm use only subintervals. At width $mk$ all intervals
have content $m\delta$, so we keep all or none before elimination.

\begin{corollary}\label{thm:anyideal}
The basis of Proposition~\ref{prop:stable} restricts to all
$R_\Omega$ simultaneously. Suppose $m\in\mathcal K_h\cap M_h$
and all roots in $\Omega$ have height at most $h$. Discard the marks
whose corner intervals have content outside $\Omega$.
Then $b_m\in R_\Omega$ exactly when the coordinates of all discarded
marks vanish throughout $Q_m$. Equivalently, for each discarded mark
$j$ we require
\[ \langle m,v\rangle\ge0\qquad\bigl(v\in\Vertices(T(e_j))\cup\Vertices(T(-e_j))\bigr). \]
\end{corollary}
\begin{proof}
The formulas for the marks and their triangular inverses use only
subintervals, except when we eliminate an entry at a trace $rk$. In that
case $r\delta\in\Omega$, so the lower ideal contains the content of every
interval of length at most $rk$, regardless of its starting site.

Adjoining the discarded entries after elimination is a polynomial extension.
Hence a regular section lies in $R_\Omega$ exactly when its Newton
polytope lies in the coordinate subspace of the allowed marks and tags. By
the convex hull formula of Proposition~\ref{prop:stable}, this holds
precisely when it holds for each basis summand. The two sets of inequalities
express $\ell_{e_j}(m),\ell_{-e_j}(m)\ge0$, so they say that the
$j$-th coordinate vanishes throughout $Q_m$.
\end{proof}

Thus one list of polytopes $T(\pm e_j)$ suffices for all lower ideals
at height $h$. The contents of the marks failing either test generate
the smallest lower ideal supporting $b_m$. By homogeneity this ideal
is the same for $b_{nm}$, $n\ge1$. For $h\ge\max\{1,H(\beta)\}$,
the union over the lattice points of the degree slice gives the smallest
lower ideal preserving the multiplicity for the given triple.

Choose $h\ge2$ so that $\operatorname{ht}\xi\le h$ for all
$\xi\in\Omega$. Let $J$ index the tags and the marks whose corner
intervals have content in $\Omega$, with the order induced from height
$h$. Freeze the last mark on each nonempty chain in $J$. The tags
$t_j,s_{j+1}$ are mutable exactly when $(j,2)\in J$.

\begin{theorem}\label{energy:all}
These coordinates give a homogeneous upper LP presentation of
$R_\Omega$, with the same ordinary exchanges at the remaining
mutable variables. Its heads are the lattice points of a
computable pointed rational polyhedral cone in these coordinates.
Each degree slice is bounded, and its lattice points index a basis of the
corresponding homogeneous component. The algebra is finitely generated
and factorial. Inclusions of lower ideals preserve the labels and
normalized basis elements of Proposition~\ref{prop:stable}.
\end{theorem}

\begin{proof}
As in Corollary~\ref{thm:anyideal},
$R_\Omega=R_h\cap\C[x_j^{\pm1}:j\in J]$. Taking degrees in the discarded
matrix entries shows that $R_\Omega$ is factorially closed in $R_h$.

The remaining exchanges use only $J$. For marks the recursion of
Proposition~\ref{src:recursive} uses subintervals of the successor
and any entries needed for determinant elimination, all allowed by
Corollary~\ref{thm:anyideal}. For tags use the width-two formula.

If a variable in $J$ becomes frozen on restriction, its exchange
polynomial has two distinct exponents in a discarded variable, namely the
missing successor in \eqref{src:recursiveeq} for a mark ($B_v^0\ne0$), or
the missing width-two mark for a tag. The difference between the largest and
smallest exponents of that variable is additive under multiplication. Hence
the exchange polynomial cannot divide a nonzero Laurent polynomial in the
coordinates indexed by $J$. Membership in the adjacent Laurent ring is
therefore equivalent to nonnegativity of the exponent of the newly frozen
coordinate.
The other divisibilities descend to the ring with polynomial
frozen variables since the exchanges are coprime to each
coordinate. This identifies $R_\Omega$ with the upper bound in
$J$, hence with the upper LP algebra by \cite[Theorem~1.3]{Starfish}.

Invert the frozen variables in both algebras. Given $m\in\Z^J$, extend it
by zero and choose a section of $\mathcal A_h$ with this head. Taking the
constant term in the discarded variables preserves the head and all
divisibility conditions at the mutable coordinates of the smaller seed,
since their exchange polynomials involve only variables in $J$.
This proves the analogue of Theorem~\ref{negative} for the smaller seed.
Section~\ref{cones} now applies, including the proofs of finite generation
and flat degeneration. Factorial closure in $R_h$ implies factoriality.
Finally take $f\in R_\Omega$ with head $m$. The smallest polytopes
for $m$ in the two localizations both lie in $\Newt f$, hence in the
coordinate space on $J$. In either localization, a section supported
in $\Newt f$ has nonnegative exponents at its own terminals. It is
therefore regular and, since it uses only $J$, lies in $R_\Omega$.
Each polytope can thus be realized in the other localization. Minimality
in both directions gives equality, and the same argument identifies
the spaces used for normalization in Proposition~\ref{prop:stable}.
Propositions~\ref{prop:stable} and~\ref{prop:allseeds} now apply
to $R_\Omega$.
\end{proof}

Call the coefficient $\xi_i$ of $\alpha_i$ in $\xi$
its \emph{energy at $i$}. For nonempty $I\subseteq S$ and
$e\in\N$, take
\[ \Omega=\{\xi>0:\xi_i\le e\text{ for all }i\in I\},\qquad \mathfrak q_{I,e}=\frakn_-\Big/\!\bigoplus_{\xi>0,\ \xi\notin\Omega}\mathfrak g_{-\xi}, \qquad \T^I_{[e]}=R_\Omega . \]
The ideal is finite because any interval of length $k(e+1)$
visits every site $e+1$ times. The bound applies to individual
roots, so products can have energy greater than $e$.
Let $l_1,\ldots,l_s$ be the numbers of vertices of the
path components of $S\setminus I$, with $s=0$ for
$I=S$. The seed has
\[ 2k+e(k^2-1)+\sum_{a=1}^s\binom{l_a+1}{2} \]
extended variables. The seed includes all widths through $ke$, with one
omission at each trace. For $1\le l<k$, an interval of length $ke+l$
contributes a mark precisely when its last $l$ sites avoid $I$. For
$e\ge1$ the same chains are nonempty as at height
$ke$, so the number of frozen variables is as in Theorem~\ref{src:seed}.
For $e=0$, let $n=k-|I|$.
Of the nonempty chains, $n$ begin at width one and $n-s$
at width two. The latter make $2(n-s)$ tags mutable, leaving
$2k+s$ frozen variables.

If $\beta_i\le e$ for every $i\in I$, all PBW monomials of
degree $\beta\in Q_+$ use only allowed roots, so the slice gives
the full multiplicity. We say a Lie quotient \emph{preserves degree
$\beta$} if all sections of root degree $\beta$ factor through
its enveloping algebra. We order quotients by factorization.
\begin{corollary}\label{energy:min}
For $\beta\in Q_+$, set $e=\min_i\beta_i$ and $I=\{i:\beta_i=e\}$.
Then $\mathfrak q_{I,e}$ is the smallest Lie quotient that
preserves degree $\beta$ for all dominant integral $\lambda,\mu$.
\end{corollary}
\begin{proof}
It suffices to test root-graded ideals. A homogeneous functional
on $U$ vanishing on the enveloping ideal generated by a Lie
ideal $\mathfrak j$ has the same property for each translate of
$\mathfrak j$ by the torus scaling the generators $f_i$
independently. It therefore factors through the quotient by the
sum of the translates, a root-graded ideal containing $\mathfrak j$.

The simple root coefficients of a positive root $\xi$ differ
by at most one. Hence $\xi\le\beta$ exactly when
$\xi_i\le e$ for every $i\in I$. If the quotient kills a
nonzero vector of weight $-\xi$ for such a root, it also kills
its product with simple generators of total degree $\beta-\xi$.
This product is nonzero by PBW. Choose
$\lambda_j,\mu_j\ge\beta_j$ for all $j$. Then neither
filtration imposes any condition in degree $\beta$, and
$\lambda+\mu-\beta$ is dominant because
$\langle\beta,\alpha_j^\vee\rangle\le2\beta_j$.
The quotient would therefore decrease the multiplicity.
\end{proof}

\section{Schur positivity via the facet inequalities}\label{sec:comparison}

We seek an order in which interchanging the factors preserves every
mark exponent. In this order the two families of tag coordinates
of a facet normal will differ by a constant and at most one interval
indicator. This will allow us to compare the slices by translation.

\subsection{An order compatible with inversion}\label{sec:invorder}

The involution
$\iota$ given by $g\mapsto g^{-1}$ and $t_i\leftrightarrow s_i$
exchanges the left and right actions up to sign. It preserves
every $R_\Omega$ because each inverse entry uses only subintervals.
On $[i,i+n]$, Jacobi's complementary minor formula identifies the upper
right $r\times r$ minor of $g^{-1}$ with the upper right minor of $g$
of size $n+1-r$, up to sign. Since inversion also anticommutes with each
$Z_m$, every odd-width mark is an eigenvector of $\iota$ with eigenvalue
$\pm1$.

An even mark $W=X_{i,n}$ has tags $t_js_{j+1}$ for
$j=i+n/2-1$. Let $P$ be the preceding mark on its chain, or
$t_js_{j+1}$ if $W$ is the first mark. On this \emph{even chain at $j$}
we want the head of $\iota(W)/W$ to be
$\kappa_j=t_{j+1}s_j/(t_js_{j+1})$.

Consider $k=3,h=2$ and the grade-zero fundamental weights
$\Lambda_i$. In root degree $\alpha_0+\alpha_1$, the section space
for $(\Lambda_0,\Lambda_1)$ is spanned by $W=X_{0,2}$.
For the reversed pair it is spanned by
\[ \iota(W)=\frac{X_{0,1}X_{1,1}}{t_0s_1}-\kappa_0 W . \]
Indeed the only matrix monomials are $a_{0,1}a_{1,1}$ and $a_{0,2}$.
By \eqref{rep:actions}, $D_1^L$ forces the coefficient of the product
to vanish for the first pair, and $D_0^L$ forces the two coefficients
to sum to zero for the second. The width order selects the first
summand of $\iota(W)$, so the unique lattice points of these
two slices have different mark exponents.

Call $(i,n)$ a \emph{changed position} if $n$ is even and we
minimize $W=X_{i,n}$ in the width order. At each such position,
replace the exponent vector of $W$ in the lattice basis by that of
\begin{equation}\label{eq:changeinv}
 U_{i,n}=\frac{X_{i,n-1}X_{i+1,n-1}}{WP}
\end{equation}
in global indices. For instance, at width two we have
$\iota(W)/W=U_{i,2}-\kappa_i$. Minimizing the exponent of
$U_{i,2}$ before comparing tags selects $-\kappa_i$, as desired.
At larger even widths the same subtraction compares the ratios for
two successive marks on a chain.

The change of basis is triangular in width with diagonal entries
$\pm1$, hence unimodular. All marks in \eqref{eq:changeinv} are
ordinary. Above a trace $B$ a changed position has offset
$2\le u<k$ and local start
$a\notin \mathcal S_u$. Since $\mathcal S_u=\{c_{u-1}-1,c_{u-1}\}$ and
$\mathcal S_u+1=\mathcal S_{u-2}$, neither neighbour nor the predecessor
has centre zero.

To order the new basis vectors, recall the nested cyclic intervals
$I_t$ of Section~\ref{orders}. For either parity and $2\le u<k$,
let $r(a,u)$ be the first index for which the interval contains
all sites strictly between $a$ and $a+u$. Thus, modulo $k$,
\[ E(a,u)=[a+1,a+u-1],\qquad r(a,u)=\min\{0\le t<k:E(a,u)\subseteq I_t\}. \]
Since $I_{k-1}$ is the full cycle, this index exists.
We have $r(a,u)\ge u$ precisely for $a\notin\mathcal S_u$,
since $I_{u-1}$ contains exactly two intervals of length $u-1$.
In the new basis compare first the unchanged marks as in
Section~\ref{orders}. Then minimize the $U_{i,n}$, first
those below the first trace in increasing order of $(n,i)$,
then the others in increasing order of $(B,r(a,u),u,a)$,
using least nonnegative residues. Finally minimize the tags.
This \emph{inversion order} restricts to every lower ideal because the two
neighbours and the predecessor in \eqref{eq:changeinv} use only subintervals
of the original interval. We still record heads in the original
coordinates. Denote the cone for this order by $\mathcal K_h^\iota$.

\begin{proposition}\label{prop:invorder}
For the inversion order the cone and basis assertions of
Theorems~\ref{main:B} and~\ref{energy:all} hold, and
$\hd(\iota(W)/W)=\kappa_j$ on the even chain at $j$.
The heads in degrees $(\lambda,\mu,\beta)$ and
$(\mu,\lambda,\beta)$ have the same set of mark exponents.
\end{proposition}
\begin{proof}
Extend heads to fractions by division. Number the marks on each even
chain from one, skipping omissions. For the $q$-th mark set
$R(W)=(-1)^q\iota(W)/W$ and start with $R(t_js_{j+1})=\kappa_j$.
Then
\begin{equation}\label{eq:invratio}
 R(W)-R(P)=
 \begin{cases}
     (-1)^q U_{i,n}&\text{at a changed position},\\
    W^{-1}f&\text{otherwise},
 \end{cases}
\end{equation}
where $f$ uses only smaller widths and tags. At a changed position
of width $2r$, Jacobi's sign is $(-1)^{r(r+1)}=1$, so the first
identity follows from \eqref{cond}. Otherwise the corner coefficient
of $W$ is $\pm P$ by Proposition~\ref{src:triangle}, and inversion
negates the corner entry modulo smaller widths.

In the new basis all tag monomials precede the $U$'s. Every term of
$W^{-1}f$ comes later, since we maximize each unchanged even mark before
comparing the $U$'s. On summing \eqref{eq:invratio} along the chain we
find that $R(W)$ has leading term $\kappa_j$ with coefficient one.
Together with the odd-width case, this shows that inversion preserves the
mark exponents in the head of each Laurent monomial.

The change of lattice basis fixes the tag sublattice, so the new
mark exponents depend only on the old ones. In a homogeneous Laurent
expansion the mark exponents determine the tag exponents. Since we
compare marks before tags, the images under inversion of distinct
monomials have distinct heads in the same order. Thus their leading
terms cannot cancel.

By Section~\ref{cones} and the constant coefficient argument
of Theorem~\ref{energy:all} it remains to prove
Theorem~\ref{negative} for the new order. Assume $k\ge3$,
$h\ge2$, since otherwise there are no changes. On each even
chain let $W_j^*$ be the terminal. The ratios $R(W_j^*)$
belong to $\mathcal A_h$ and their heads have product one.

\smallskip
\noindent\emph{Recovering the reciprocal heads.}
List the $U$'s in reverse order of comparison. At each height we
use an initial segment of this reversed list, specified below.
If the exponent of $U$ is compared before that of another
variable $U'$ in the list, then $U'$ is the smaller monomial
because its exponent at $U$ is zero.
On each chain subtract from $R(W_j^*)$ the signed terms of
\eqref{eq:invratio} already treated at this height, and denote the
result by $R'_j$. For the next $U_{i,n}$, on chain $j$, we have
\[ \hd\Bigl(\prod_b R'_b-1\Bigr)=U_{i,n}/\kappa_j . \]
Since $\prod_b\kappa_b=1$, the constant term cancels. The least remaining
linear term is $U_{i,n}/\kappa_j$ up to sign, and it precedes every term
of higher degree in the remaining $U$'s. In a
product involving remainders $W^{-1}f$, take the largest width
of those $W$'s. At that width some unchanged maximized exponent
is negative and none is positive, since each $U$ has zero
unchanged coordinates in the new basis. Such a product comes
later.

On chain $b$ let $G_b$ be the product of $WP$ over the
positions already treated, with multiplicities. Each $G_b R'_b$
belongs to $\mathcal A_h$ since $G_b$ clears every denominator
introduced by subtraction. Thus for $G=\prod_b G_b$ we have
\[ G\Bigl(\prod_b R'_b-1\Bigr)=\prod_b(G_b R'_b)-G\in\mathcal A_h . \]
At each step we start with $W$ and both neighbours available.
All preceding steps have made their predecessors available, so we
can multiply this section by one with head $G^{-1}$ and then by
$R(W_j^*)$, whose head is $\kappa_j$. This gives the head
$U_{i,n}$. Cancelling the neighbours in \eqref{eq:changeinv} and
multiplying by $W$ now gives $1/P$, completing the step.

At even heights below the first trace we need only consider the new width,
where $W$ and its neighbours are terminals. Width two recovers the
reciprocals of both tags. At odd heights in this range and at heights
$B,B+1$, the new marks precede all narrower ones, so the original proof
applies.

Let $h=B+l$, $2\le l<k$. For either parity, denote a mark and its
predecessor by $W,P$. Consider the positions
$(a,B+u)$ with $2\le u\le l$ and $r(a,u)\ge l$
in decreasing order of $(r(a,u),u,a)$. The even widths
give the required initial segment of the reversed list. At odd widths we still
minimize $W$ before comparing smaller widths, so the head in \eqref{cond}
is the product of the two neighbours divided by $P$.

We check that $W$ and both neighbours are available. Any of the three
that is nonterminal has a successor with start and offset
$(a',u')$ equal to $(a-1,u+2)$, $(a-1,u+1)$ or $(a,u+1)$.
In each case $E(a',u')$ contains $E(a,u)$, so
$r(a',u')\ge r(a,u)$. Since $u'>u$, even a tie places
the successor first. In particular we recover the predecessor of every
width-$h$ mark outside $\mathcal S_l$.

For $b\notin I_{l-1}$ this also makes $A_b,Y_{b-1},Y_b$
available. Use $u=2$ at $b-1$ and $u=3$ at $b-2,b-1$,
since each $E$ contains $b$. For $l=2$ both $Y$'s
are terminals. In \eqref{travel} take the leading part by
comparing only unchanged marks above $B$. Both corner
expansions follow maximized positions throughout. Rewriting a
changed mark introduces only its own $U$ and narrower marks.
It therefore leaves the first negative exponent at a discarded
maximized position unchanged. At $B$ the order is unchanged. The same subtractions
produce the heads $1/D_b$ outside $I_{l-1}$, so \eqref{firstinc} again
makes both corner coefficients available.
The two maximized marks of width $h$ still come first and occur in no
$U_{i,n}$. Hence the heads in the bracket table of Section~\ref{negproof}
are unchanged. This completes the induction.
\end{proof}

By Proposition~\ref{prop:transition} we have a piecewise unimodular
homeomorphism $\Psi_h\colon\mathcal K_h\to\mathcal K_h^\iota$
sending each width label to the inversion label of the same $b_m$.
In the width-two example let $m$ be the exponent of
$X_{0,1}X_{1,1}/(t_0s_1)$. Then $\Psi_2(m)$ is the exponent
of $\kappa_0 W$. Since $\Psi_2$ fixes the nonnegative orthant,
it cannot be linear. Moreover $m\in\mathcal K_2\cap M_1$ but
$m\notin\mathcal K_1$, since its tag exponents at $t_0,s_1$
are negative. The exponent of $W$ vanishes at $m$ and equals
one at $\Psi_2(m)$. This is why Corollary~\ref{thm:anyideal}
tests the discarded coordinates throughout $Q_m$.

Let $\Omega$ be a lower ideal of roots of height at most $h$.
Write $E_\Omega$ for extension by zero and $\Psi_\Omega$ for
the change of order on the multiplicity cone of $R_\Omega$. Then
\[ \Psi_h E_\Omega=E_\Omega\Psi_\Omega,\qquad \Psi_h^{-1}E_\Omega=E_\Omega\Psi_\Omega^{-1}. \]
Indeed, both orders restrict, and Theorem~\ref{energy:all} identifies
the smallest polytopes under extension by zero. This proves the
identities on lattice points, hence on the cones by homogeneity
and continuity.

\subsection{The coroots in the facet inequalities}

\begin{proof}[Proof of Theorem~\ref{thm:balance}]
Fix a finite lower ideal $\Omega$ and a primitive inward facet
normal $v$ of its cone for the inversion order. Set
$d_i=v_{t_i}-v_{s_i}$. If the even chain at $j$ has last
mark $W$, then $\iota(W)$ has head $W\kappa_j$, so $d_j-d_{j+1}\le
v_W$. On an empty chain we have $d_j-d_{j+1}\le v_{t_j}+v_{s_{j+1}}$.
These bounds use disjoint sets of frozen coordinates. By
Proposition~\ref{cone} all entries of $v$ are nonnegative
integers and its frozen entries sum to one. Thus the sum of the
positive drops of $d$ around the circle is at most one. Either
$d$ is constant or $d=c\one+\one_I$, where $c\in\Z$,
$\one$ is the all-ones vector and $\one_I$ is the indicator
of a proper cyclic interval $I$.
If $d$ is nonconstant, it represents a positive real coroot up to sign,
since for $c<0$ we can use $-c-1$
full periods and the complementary interval.

For any point $m$ of the inversion cone with mark exponents $p$
and degree $(\lambda,\mu,\beta)$, let $L(p),J(p)$ denote the
contributions of the marks to the two tag gradings. Then
\[ m_{t_i}=\lambda_i-L_i(p),\qquad m_{s_i}=\mu_i-J_i(p). \]
Fixing $p$ and interchanging $\lambda,\mu$ in these formulas
defines a linear involution. By Proposition~\ref{prop:invorder}
it preserves the lattice points of the cone. These generate the
whole cone over $\R_{\ge0}$ by rationality. Thus the involution
exchanges the corresponding real slices even when they contain no
lattice points, as in Example~\ref{cone:two}.

After substitution, twice the facet inequality reads
$b_v+d\cdot(\lambda-\mu)\ge0$, where $b_v$ depends only on
$p$ and $\lambda+\mu$. Applying the inequality to $m$ and its
image under the involution yields $\lvert d\cdot(\lambda-\mu)\rvert\le b_v$.
By \eqref{eq:realorder} the same bound holds for $\lambda'-\mu'$,
using the level inequality when $d$ is constant.

Let $\Delta$ have tag coordinates $\lambda'-\lambda,\mu'-\mu$
and all mark coordinates zero. Translation by $\Delta$ therefore
embeds the first degree slice into the second in the inversion order
for every $\Omega$. At height $h$ the embedding in width coordinates is
\[ m\longmapsto\Psi_h^{-1}\bigl(\Psi_h(m)+\Delta\bigr). \]
This map is integral piecewise affine by Proposition~\ref{prop:transition}.
In a reachable seed $y$ we conjugate by the coordinate change
$m\mapsto A_y^{-1}m$. In either case replacing $\Delta$ by
$-\Delta$ gives the inverse on the image.
Translations add under composition and commute with extension by zero.
Hence the embeddings compose and restrict to every lower ideal.
Counting lattice points at a sufficient height gives
$c_{\lambda,\mu}^{\nu}\le c_{\lambda',\mu'}^{\nu}$ for every $\nu$
by Theorem~\ref{main:B}. The sums of highest weights agree, including
their grades, so complete reducibility gives the module embedding.

\smallskip
\noindent\emph{Converse.}
Repetition and common addition preserve \eqref{eq:realorder}.
We recover the smaller label sum on each interval from the
constituents supported there. Order the levels $a\ge b$, take
$r$ as in Theorem~\ref{thm:balance} and set $m=r+2$, $M=mk$.
Repeat each label vector $m$ times and add the grade-zero weight
with labels $\eta_j=a(M-1-j)$ for $0\le j<M$.
The first pair now has weakly decreasing labels on $0,\ldots,M-2$
since each original label is at most $a$.

An affine embedding implies support containment on this path. Containment on
the path alone suffices for the argument below, since it restricts to every
subinterval $I=[i,j]$. In either restriction, a vector with root
difference supported on the smaller diagram involves only lowering operators
from that diagram. All other simple raising operators commute with them and
annihilate the highest weight vectors. The restricted highest weight
determines the root difference on the subdiagram because its finite
Cartan matrix is invertible. Off the subdiagram the resulting weight
is automatically dominant, since the off-diagonal Cartan entries are
nonpositive.

Among constituents of the first product with root difference $\beta$
supported on $I$, the largest value of $\beta_i$ is
\[ \eta(I)+\min\{\lambda(I),\mu(I)\} . \]
To bound $\beta_i$, apply Proposition~\ref{rep:cutoff} in both
orders. Subtracting $\beta$ from either highest weight must
give a weight of the corresponding factor. Each fundamental
representation on $I$ is an exterior power of the defining
representation, so the first simple root occurs at most once
in the difference between its highest weight and any of its weights. The
bound follows by tensoring these representations.

To attain the bound, number the sites of $I$ from $1$ to $l=|I|$.
List the fundamental indices of each shifted weight with multiplicity.
By weak decrease of the labels, the last $t$ sites contribute at
most $t/l$ of the shorter list and the first $t$ sites at least
$t/l$ of the longer. Match the shorter list in decreasing order
to the longer in increasing order. For each pair $p,q$, taking
$t=l+1-p$ shows that $q\le t$.
For each matched pair, exterior multiplication exhibits a constituent
$\bigwedge^{p+q}\C^{l+1}$ with $\beta_i=1$.
In $\mathrm{GL}_{l+1}$ the first coordinate of the
highest weight of each of the three exterior powers is one,
so the difference has first coordinate $1+1-1=1$.
This also covers $p+q=l+1$, the determinant representation. We lift these constituents to the
affine algebra as above and multiply the corresponding nonzero
sections in the domain $\T$. Tags account for unmatched
fundamental weights and for all labels outside $I$.
This attains the bound. Containment and the upper bound for the
second product now give \eqref{eq:realorder} on $I$.

Every interval of length at most $(r+1)k$ has a translate by
a multiple of $k$ inside the path. In particular the absolute
level difference does not increase. If $a=b$, both level
differences vanish, so adding periods changes neither side of
\eqref{eq:realorder}. If $a>b$, the sum of $\lambda-\mu$
over $r$ full periods followed by any proper interval is at
least $r(a-b)-b\ge0$. Each additional period increases the
right side by $a-b$ and the left side by at most $a-b$.
\end{proof}

\begin{example}\label{ex:strict-one}
For $k=h=3$ and $\beta=\delta$, replace the grade-zero weights
with labels $(2,0,0),(0,2,0)$ by their common average $(1,1,0)$.
The multiplicity increases from one to two. In the inversion order
the mark monomial $X_{1,3}/X_{2,1}$ occurs for both pairs,
and $X_{1,2}X_{0,1}$ occurs only for the second.
Suppress the common tag factor in each degree and set
$f=a_{1,2}a_{0,1}+a_{2,2}a_{1,1}-a_{0,1}a_{1,1}a_{2,1}$. By
\eqref{rep:actions} the first space of sections is the line spanned by
$f-a_{1,3}$, and the second is the plane spanned by $a_{1,3}$ and $f$.
Maximizing $X_{1,3}$ selects the common mark monomial. In $f$,
minimizing $U_{1,2}$ before $U_{2,2}$ selects $X_{1,2}X_{0,1}$.
\end{example}

\begin{example}[Two adjacent sites]\label{ex:twosite}
We compute the change of order on a whole slice. Suppose $k\ge3$,
$h\ge2$ and $\beta=u\alpha_0+v\alpha_1$ with $u,v\in\N$.
The only matrix entries of positive degree supported on these sites
are $a=a_{0,1}$, $b=a_{1,1}$ and $c=a_{0,2}$.
Let $z=c/(ab)$ and $n=\min(u,v)$. Once we suppress the tags,
every matrix monomial of degree $\beta$ is $a^u b^v z^t$ for some
$0\le t\le n$. Thus a section has the form $a^u b^v q(z)$
with $q$ a polynomial of degree at most $n$. Set
\[ A=\max(0,u-\mu_0,v-\lambda_1),\qquad B=\max(0,u-\lambda_0,v-\mu_1). \]
By \eqref{rep:actions}, $D_0^R,D_1^L$ differentiate in $a,b$
with $c$ fixed. A term $z^t$ in $q$ contributes powers $u-t,v-t$
of $a,b$, so the two bounds are equivalent to $z^A\mid q$.
The operators $D_0^L,D_1^R$ differentiate in $a,b$ with $ab-c$
fixed. Expanding in $1-z$ gives the condition $(1-z)^B\mid q$.
All other simple root operators vanish on these polynomials.

The space is zero if $A+B>n$. Otherwise a basis consists of
$a^u b^v z^t(1-z)^B$ for $A\le t\le n-B$. At fixed degree the
exponent of $X_{0,2}$ determines the label. The width order selects
the least such exponent. In the new lattice basis the width-one
exponents are fixed and the exponent of $U_{0,2}$ is the negative
of that of $X_{0,2}$. Thus the inversion order selects the greatest
exponent of $X_{0,2}$.

If the least exponent is $t$, divisibility forces $\deg q\ge t+B$.
The basis element indexed by $t$ attains equality, so the two extreme
exponents on the smallest Newton polytope are $t$ and $t+B$.
Since $A,B,n$ scale with the degree, we can clear denominators
to obtain the same description at every rational point. In particular,
if $A+B>n$, both slices are empty by rationality. By continuity
the change of order on real points is
\[ \Psi_h\colon [A,n-B]\longrightarrow[A+B,n],\qquad t\longmapsto t+B . \]

To compare the two pairs of weights, write $\sigma_i=\lambda_i+\mu_i$
and $b_I=\min\{\lambda(I),\mu(I)\}$, using $0,1,01$ for the two
singletons and their union. Expanding the two maxima gives
\[ A+B=\max(0,u-b_0,v-b_1,2u-\sigma_0,2v-\sigma_1,u+v-b_{01}). \]
When the two pairs have the same sum, condition~\eqref{eq:realorder}
on these three intervals gives $A'+B'\le A+B$, where $A',B'$
are the analogous quantities for $\lambda',\mu'$. Thus the embedding
preserves the inversion coordinate $t+B$. Returning to width
coordinates gives $t\mapsto t+B-B'$.

For instance, take $u=v=2$ and average the grade-zero weights
with labels $(1,2,0,\ldots,0)$ and $(3,2,0,\ldots,0)$.
Then $B=1$ and $B'=0$. In inversion coordinates we have the
inclusion $[1,2]\subset[0,2]$. In width coordinates $t\mapsto t+1$
takes $[0,1]$ onto $[1,2]$, leaving $0$ as the third lattice point.
\end{example}

\subsection{Strict inequalities on a null-root string}
To quantify the gain in multiplicity, we compute the two successive
increases in dimension from height $mk-2$ to $mk$ in degree $m\delta$.
For the occurrence of components at imaginary roots see also
\cite[Section~6]{JK}.

\begin{theorem}\label{thm:strict}
Let $\lambda,\mu,\lambda',\mu'$ be dominant integral weights with
$\lambda+\mu=\lambda'+\mu'$ and $\lambda,\mu$ of positive level.
Write $S(\chi)=\{i\in S:\chi_i>0\}$ for the support of a dominant weight.
For any integer $m\ge2$, let $\nu=\lambda+\mu-m\delta$.
Under condition~\eqref{eq:realorder} we have
\[ c_{\lambda',\mu'}^\nu-c_{\lambda,\mu}^\nu\ge |S(\lambda')\cap S(\mu')|-|S(\lambda)\cap S(\mu)|. \]
In particular, replacing both weights by their average, when integral,
increases each of these multiplicities by at least the number of
sites at which exactly one of the two original labels is positive.
\end{theorem}
\begin{proof}
Let $N=mk$, $P=S(\lambda)$, $T=S(\mu)$ and
$r_h=\dim(R_h)_{\lambda,\mu,m\delta}$. We claim that
\[ r_N-r_{N-1}=|P\cup T|-1,\qquad r_{N-1}-r_{N-2}=|P\cap T|. \]
We suppress the common tags. At each height we consider the linear
map that records the coefficients of the terms involving the widest
band, modulo the determinant relation if there is one. Its kernel is
the component at the preceding height by the definition of $R_h$.

At height $N$ the terms in question are $\sum_i c_i a_{i,N}$.
The determinant equation expresses the sum of these entries in terms
of narrower bands. Hence $c$ is unique up to a constant vector,
and we may record the differences $c_j-c_{j+1}$.
For $j\notin P\cup T$, the operator $D_j^L-D_j^R$ annihilates the
section. The coefficient of $a_{j+1,N-1}$ in the result is
$c_j-c_{j+1}$, since the difference kills every width-one entry.
Thus the differences are supported on the union and sum to zero.

For distinct $p\in P$ and $q\in T$, take the coefficient of
$z^m$ in the principal minor of the full loop matrix $g(z)$ on
the proper cyclic interval $(q,p]$. Each term has total width
$N$ and content $m\delta$. Row additions within the interval
leave the determinant unchanged, so the left degree is at most one
at $p$ and zero elsewhere. Column additions give the right bound
at $q$. The vector $c$ is the indicator of $(q,p]$, so the
differences form the vector $e_p-e_q$ in the standard basis of
$\C^S$. These vectors span the zero-sum space on the union because
the graph joining the two nonempty supports is connected. This proves
the first formula.

At height $N-1$ the only monomials involving the last band are
$a_{i,N-1}a_{i-1,1}$. Their coefficients vanish unless
$i-1\in P\cap T$, as we see by applying $D_{i-1}^L$ and
$D_{i-1}^R$ separately and reading the coefficient of $a_{i,N-1}$.
For each allowed site take the consecutive minor of size $k$ with
first row $i$ and last column $i+N-1$. Apply $Z_{m-1}^{k-2}$,
followed by $Z_{m-2}$ if $m>2$, before restricting to determinant one.
Both tags are at $i-1$. The original root degree is $k(m-1)\delta$,
so the differentiated minor has degree $m\delta$.

Number rows and columns from zero. In the cofactor of $a_{i,N-1}$
the entry in row $u$, column $v$ has width $(m-1)k+v-u$, with
$1\le u\le k-1$ and $0\le v\le k-2$. No entry has width
$2(m-1)k$ or more. Thus the first $k-2$ derivatives must act on
distinct rows with $v\ge u$, forcing $v=u$ for $1\le u\le k-2$.
The remaining entry has width $(m-2)k+1$, which becomes one
after the last derivative if $m>2$. The permutation interchanges
the first and last indices. Thus the corner coefficient is
$-(k-2)!\,a_{i-1,1}$. This proves the second formula.

The common sum fixes the union of the supports. By \eqref{eq:realorder}
on singletons, the intersection can only grow. On a full period the
same condition ensures that both new levels are positive. Theorems~\ref{main:B}
and~\ref{thm:balance} compare the dimensions at height $N-2$.
Adding the two increments and applying Proposition~\ref{rep:cutoff}
at height $N$ gives the bound. For the average both supports equal
the original union.
\end{proof}

The bound is sharp. For $k=m=2$ take the two label vectors
$(2,0),(0,2)$ and replace both by $(1,1)$. In degree $2\delta$
the interval in Example~\ref{cone:two} is the singleton $\{2\}$
for both pairs. At heights $2,3,4$ the dimensions are therefore
$1,1,2$ before averaging and $1,3,4$ afterwards.
The restriction $m\ge2$ is necessary. In Example~\ref{ex:strict-one}
the gain at $m=1$ is one, although the supports differ at two sites.

\smallskip
\noindent\emph{Several factors.}
We obtain an affine analogue of the sorting theorem of Lam,
Postnikov and Pylyavskyy \cite[Theorem~13]{LPP}.

\begin{corollary}\label{cor:sort}
Suppose the sum $\chi$ of $q\ge2$ dominant integral weights
$\lambda^{(j)}$ has level divisible by $q$. List the sites in
the order $0,\ldots,k-1$, each $i$ repeated $\chi_i$ times. Distribute
the list cyclically among factors $1,\ldots,q$. Let $\sigma^{(j)}$
have the grade of $\lambda^{(j)}$ and labels counting the sites
assigned to factor $j$. Then
\[ \bigotimes_{j=1}^q V(\lambda^{(j)})\ \hookrightarrow\ \bigotimes_{j=1}^q V(\sigma^{(j)}). \]
If all initial levels are positive, the multiplicity of
$V(\chi-m\delta)$ increases for every $m\ge2$ by at least
\[ \sum_{i\in S}\bigl(\min(q,\chi_i)-\#\{j:\lambda^{(j)}_i>0\}\bigr). \]
\end{corollary}
\begin{proof}
We apply Theorem~\ref{thm:balance} to pairs with fixed sum.
Only the total grade matters, since shifting a grade twists
a factor by a one-dimensional module. If two levels differ by at
least two, order the pair $\lambda,\mu$ so that
$d=\sum_{i\in S}(\lambda_i-\mu_i)\ge2$. Define $f$ on $\Z$
by $f(0)=0$ and $f(t+1)-f(t)=\lambda_t-\mu_t$. Take the increments of
$F\circ f$ as new label differences, where
$F(u)=u-2\lfloor u/d\rfloor$. Since $F(u+1)-F(u)=\pm1$,
on every interval the difference keeps its parity and its absolute
value cannot increase. Thus \eqref{eq:realorder} holds, and on
single sites this gives nonnegative integral labels.
As $f(t+k)=f(t)+d$ and $F(u+d)=F(u)+d-2$, the new labels are
periodic and one unit of level passes to the smaller factor.
The sum of squared levels decreases. Since the mean is integral,
we can continue until all levels agree.

Now distribute the combined ordered list of any two factors
alternately, starting with the earlier factor. Its even length
ensures alternation across periods. On every interval the absolute
difference is zero or one, the least allowed by parity, proving
\eqref{eq:realorder}. As in \cite{LPP}, read the first entries of
the $q$ lists in order, then the second entries, and so on.
Each nontrivial pair sort orders a subsequence and strictly reduces
the number of inversions. Once all pairs are sorted, so is the list.

Positive levels stay positive. Each extra copy of
$V(\lambda+\mu-m\delta)$ for a pair contributes a copy of
$V(\chi-m\delta)$ by tensoring highest weight vectors.
The bound in Theorem~\ref{thm:strict} equals the increase in the
sum of the two support sizes, since their union is fixed. These
increases telescope, and $\min(q,\chi_i)$ final supports contain $i$.
\end{proof}

Divisibility is essential in general. For $q=2$, $k=3$ and $\chi=\rho$,
the constituent of highest weight $\rho-\alpha_i-\alpha_j$,
$i\ne j$, occurs exactly when the two sites go to different factors.
On these sites the trivial representation occurs in the product of
the two fundamental $A_2$-modules but is absent from the adjoint
module. Each pair can be separated, but no split separates all three.

\section{One cone for all positive levels}\label{sec:change}

We realize the two dual multiplicity spaces in Theorem~\ref{main:D}
as common kernels of powers of root operators in $V(\mu)$.
An equality at the top of the string reduces the problem there
to finite type $A$ and determines a Weyl group conjugation of the
operators. The three finite weights are spectra of Hermitian matrices.
We use their eigenvalue gaps to bound the loop degrees acting on the
kernels down to depth $D$. We then shorten an affine Weyl translation in such
a way that the kernels can only grow. A degeneration proves equality.

Assume $a\ge b>0$ and $\lambda+\mu-\nu\in Q$. By shifting
$\lambda,\mu$ along $\delta$ and applying the combined shift to $\nu$,
we may take both highest weights to have grade zero.

\subsection{The top of the string}
Let $W$ be the affine Weyl group. For $i\in S$ choose a Cartan element
$x_i^\vee$ with $\alpha_j(x_i^\vee)=\delta_{ij}$. In the loop
realization graded by $x_i^\vee$, the \emph{mode} of
$X(q)=X\otimes\zeta^q$ is $q$.
The finite Lie algebra is $\mathfrak{sl}_k$ on the other
sites, ordered from $i+1$ to $i+k-1$. Write $\bar\chi$
for the finite part of a weight $\chi$, the traceless diagonal
whose successive differences are the labels at these sites.

For $J\subseteq S$ let $W_J$ be the subgroup generated by the simple
reflections $s_j$ for $j\in J$. Write $W^i$ for the minimal-length
representatives of $W/W_{S\setminus\{i\}}$. The length $\ell(w)$ counts
the \emph{inversions} of $w$, the positive roots $\alpha$ with
$w\alpha<0$. For $w\in W^i$ set
$d_i(w)=\sum_{\alpha>0,\,w\alpha<0}\alpha(x_i^\vee)$.
Take $u_1,u_2,v\in W^i$ such that the Schubert class of
$v$ has coefficient one in the product for $u_1,u_2$ on
the corresponding partial flag variety, with codimensions
given by length. Require $d_i(v)=d_i(u_1)+d_i(u_2)$.
The associated \emph{slack} is the integer
\[ s=(u_1^{-1}\lambda+u_2^{-1}\mu-v^{-1}\nu)(x_i^\vee). \]
The weight in parentheses lies in $Q$, which also makes $s$ independent
of the choice of $x_i^\vee$. Subtracting
$\delta$ from $\nu$ increases every slack by one.
The inequalities $s\ge0$ are those of
\cite[Theorem~1 and Section~7.2]{Ressayre}, using the numbering of
the preprint.

Thus any occurring translate $\nu+r\delta$ satisfies $r\le s$
for every slack $s$. The next lemma shows that the least slack
is computable and that the corresponding translate occurs without
scaling. Its last assertion lets us move the weights off the walls
while keeping one minimizing inequality fixed. We use the reduction
in \cite[Proposition~4 and the proof of Theorems~3 and~4]{Ressayre}.

\begin{lemma}\label{lem:topshort}
The top is $\nu^\circ=\nu+r\delta$, where $r$ is the computable minimum
of the slacks. One inequality realizes this minimum both at
$(\lambda,\mu,\nu)$ and along a sequence of strictly dominant rational
triples of the same levels converging to it.
\end{lemma}
\begin{proof}
For $w\in W^i$, write $x_i^\vee-wx_i^\vee=\sum_j c_j\alpha_j^\vee$, where
$c_j=c_j(w)\ge0$ by dominance of $x_i^\vee$. Pairing with the Weyl
vector, we find
$\sum_j c_j=d_i(w)\ge\ell(w)$, since every inversion has positive
$i$-degree. Invariance of the bilinear form implies
$\sum_j(c_j-c_{j+1})^2=2c_i$. Thus each $c_j$ differs from
$d_i(w)/k$ by at most $\sqrt{2kc_i}$, where
$\sqrt{c_i}\le\sqrt{2k}+\sqrt{d_i(w)/k}$.

Let $c(w)=(c_j(w))_j$ and $d=d_i(v)$. Then
\[ s-\beta_i=\nu\cdot c(v)-\lambda\cdot c(u_1)-\mu\cdot c(u_2). \]
If we replace each $c_j(w)$ by its mean $d_i(w)/k$, the right side becomes
$(b\,d_i(u_1)+a\,d_i(u_2))/k\ge bd/k$, with error at most
$2(a+b)(2k+\sqrt{2d})$. Comparison with the identity at $i$ forces
$s\le\beta_i$ at a minimum. This bounds $d$ and all three lengths in
terms of $a,b,k$.

Pullback to the full flag variety preserves the Schubert indices. Billey's formula
\cite{Billey}, in the Kac--Moody setting of \cite[Theorem~3.9]{Willems},
determines the restriction matrix on the finite Bruhat interval $[1,v]$.
This matrix is triangular with nonzero diagonal, so we can recover the
product coefficients before setting the equivariant parameters to zero.

Move each label vector linearly towards its average, keeping the grades
fixed. The length bound leaves finitely many candidate slacks, all affine in
the parameter. One is minimal for all sufficiently small positive parameters
and at zero.

At $\nu^\circ$ all slacks are nonnegative and one vanishes. By
Ressayre's Theorem~1 \cite{Ressayre} the triple occurs after scaling.
For the chosen equality his Theorem~2 identifies the multiplicity at
each integral scale $N\ge1$ with the Levi multiplicity for
$Nu_1^{-1}\lambda,Nu_2^{-1}\mu,Nv^{-1}\nu^\circ$. Indeed the ordinary
Schubert coefficient is one. Minimality of the coset representatives
gives Levi dominance. At scale one the transformed difference lies in
$Q$, and equality says its $\alpha_i$-coefficient is zero.
It therefore belongs to the root lattice of the finite
$\mathfrak{sl}_k$ obtained by deleting $i$. In particular it
vanishes on the Levi centre, so restriction to $\mathfrak{sl}_k$
preserves the multiplicity at every scale. Type $A$ saturation
\cite{KT} now gives occurrence at scale one. Every higher translate
violates the chosen inequality.
\end{proof}

Fix such an inequality and set $w=v^{-1}$. We now pass from its
Schubert index $v$ to the operators defining the multiplicity space.
For $j\in S$ write $w\alpha_j=\gamma_j+n_j\delta$.
An affine Weyl translation changes only the coefficient of $\delta$,
and the finite Weyl group permutes the $k$ indices. Hence the
finite roots $\gamma_j$ still form a directed cycle on those indices,
and $\sum_j n_j=1$ since $w\delta=\delta$. Let $\sigma_j$
be the sign of
$w\alpha_j$, let $e_\alpha$ be a nonzero vector of a real
root space, and set $\eta=w(\nu^\circ-\lambda)$.
For $d\in\Z$ the dual multiplicity space at $\nu^\circ-d\delta$
identifies with
\begin{equation}\label{eq:prv}
 \mathcal M_d=\{u\in V(\mu)_{\eta-d\delta}:
 e_{\sigma_j w\alpha_j}^{\,m_j+1}u=0\ \text{for all }j\},
 \qquad
 m_j=\begin{cases}\lambda_j&\sigma_j=1,\\
                   \nu_j&\sigma_j=-1.\end{cases}
\end{equation}
Formula~\eqref{eq:prv} is a conjugate of the tensor product criterion
\cite[Proposition~5.1]{JK}. The functionals of Proposition~\ref{rep:cutoff}
act on $V(\mu)_{\nu^\circ-d\delta-\lambda}$ and vanish on the images of
$f_j^{\lambda_j+1}$. The contravariant form identifies them with vectors
annihilated by $e_j^{\lambda_j+1}$. We apply $w$ using Weyl group lifts
that preserve the form on each simple string.

When $\sigma_j=-1$, the conjugated operator lowers the weight on an
$\mathfrak{sl}_2$-string. At weight $\lambda_j-\nu_j$ the numbers
$L,R$ of available lowering and raising steps satisfy
$L-R=\lambda_j-\nu_j$. Thus $L\le\lambda_j$ is equivalent to
$R\le\nu_j$, explaining the second exponent in \eqref{eq:prv}. The
argument applies to any $w\in W$.

In \eqref{eq:prv} the operator for site $j$ has mode $|n_j|$.
If this mode is very large, we would like to decrease it without
changing the kernel. We need a bound that holds on $\mathcal M_d$
itself, since the ambient weight space can have arbitrarily large
depth in $V(\mu)$. This is where the choice of $w$ matters.

\subsection{Crossings of spectra}
For each strictly dominant triple in Lemma~\ref{lem:topshort}, shift the
third weight along $\delta$ until the chosen slack vanishes. Denote these
perturbed weights by $\lambda,\mu,\nu$, still of levels $a,b,a+b$.
The shift leaves all slacks nonnegative. Clear denominators in the
weights, the simple root coefficients of their difference and the
transformed traceless diagonals. Ressayre's Theorem~1 gives occurrence
at a further multiple, say at total scale $N$. The same Levi reduction
then gives positive finite multiplicity. The scaled diagonals are integral
highest weights of $\mathrm{GL}_k$ with trivial central character, so the
multiplicity agrees with that for $\mathfrak{sl}_k$.

By \cite[Theorem~11]{Fulton} these scaled weights are the spectra
of two Hermitian matrices and their sum. To apply the theorem to
partitions, twist the two factors by powers of the determinant and
the third representation by their product, then subtract the
corresponding scalar matrices. Dividing the three matrices
by $Na,Nb,N(a+b)$, respectively, gives $X,Y,Z$ with
$tX+Y=(1+t)Z$, $t=a/b$, and decreasing spectra
\[ x=\overline{u_1^{-1}\lambda}/a,\qquad y=\overline{u_2^{-1}\mu}/b,\qquad z=\overline{w\nu}/(a+b). \]
For $s\ne l$ the differences $x_s-x_l$, $y_s-y_l$ and $z_s-z_l$
are nonintegral. An integral difference would make one of the perturbed
weights vanish on a real coroot, contradicting strict dominance.
For integers $q\ge1$ let $D_q(x)=\{(s,l):x_s-x_l>q\}$, and similarly for $y,z$.
Pairing with $\lambda$ identifies the inversions of $u_1$ with the roots
$q\delta-(\epsilon_s-\epsilon_l)$ for $(s,l)\in D_q(x)$, where the
$\epsilon_s$ are the coordinate weights. The same description applies to
$u_2,v$. The three families of diagrams are constant along the sequence.
We use them even when the limit lies on a wall.
For a set $D$ of pairs, let $P_D$ be coordinate projection
onto the span of the matrix units $E_{ls}$ with $(s,l)\in D$.

The next lemma relates the inversions at each mode $q$.
The diagram $D_q(z)$ contains $D_q(x)$, and the number of
remaining pairs is $|D_q(y)|$. We also obtain a bound on the norm
of the normalized spectrum $y$ independent of the levels.

\begin{lemma}\label{lem:specshort}
For every $q\ge1$ we have $D_q(x)\subseteq D_q(z)$.
For some $C\in\mathrm{SL}_k$ independent of $q$, the map
\[ U\longmapsto(P_{D_q(x)}U,P_{D_q(y)}(CUC^{-1})) \]
is an isomorphism from $\operatorname{im}P_{D_q(z)}$ onto
$\operatorname{im}P_{D_q(x)}\oplus\operatorname{im}P_{D_q(y)}$.
Moreover, for
$p=(1+t)z-tx$ we have
$\|p\|_1\le\|y\|_1\le 2k-1$, where
$\|y\|_1=\sum_s|y_s|$.
\end{lemma}
\begin{proof}
Use the Hilbert--Schmidt inner product. In an eigenbasis of $Z$ ordered by
decreasing eigenvalue, the source is the spectral subspace of
$-\operatorname{ad} Z$ for eigenvalues above $q$. The pair of
orthogonal projections to the corresponding spaces for $X,Y$
is injective. A nonzero element of the kernel would have
Rayleigh quotient at most $q$ for both operators and greater
than $q$ for their weighted mean. Since $\ell(v)=\ell(u_1)+\ell(u_2)$,
the dimensions agree after summation over $q$, hence at each $q$.

In eigenbases of $X$ and $Y$, these projections have the form in the
statement with first component $P_{D_q(x)}(AUA^{-1})$ for some pair
$A,C$. Invertibility holds for a generic pair simultaneously in the
finitely many relevant degrees. Factor $A=A_+A_-$
into upper and lower triangular matrices. Conjugation by
$A_-$ preserves the source because $(s,l)\in D_q(z)$ implies
$(s',l')\in D_q(z)$ for $s'\le s$ and $l'\ge l$. Similarly,
conjugation by $A_+$ preserves the kernel of the first projection.
Changing bases in the source and the first quotient, we may take $A=1$ and
replace $C$ by $CA_-^{-1}$ up to a scalar. Surjectivity of the first
projection forces $D_q(x)\subseteq D_q(z)$.
Call the pairs in $E_q=D_q(z)\setminus D_q(x)$
\emph{crossings} at $q$. Then $|E_q|=|D_q(y)|$.

The sets $E_q$ need not be the diagrams $D_q(y)$. The equality
of their cardinalities suffices because a pair $(s,l)$ contributes once for each positive integer $q$
with $x_s-x_l<q<z_s-z_l$.

By Lidskii's inequality \cite[(4)]{Fulton}, $p$ lies in
the convex hull of permutations of $y$. In particular
$\|p\|_1\le\|y\|_1$. To bound the second norm, write
$\Phi_h(u)=\sum_{s,l}(u_s-u_l-h)_+$, with $c_+=\max(c,0)$.
For a pair $(s,l)$ crossing $m>0$ times, the last crossing is at
$f=\lfloor z_s-z_l\rfloor$. Since $x_s-x_l<f-m+1$,
we have $p_s-p_l>f+t(m-1)$. Summing over pairs that cross
and using convexity gives
\[ \sum(f-1)+t\sum(m-1)\le\Phi_1(p)\le\Phi_1(y) \le\sum_{q\ge1}|D_q(y)|=\sum m . \]
Since $t\ge1$, $\sum(f-1)$ is at most the number of
such pairs. Thus
\[ \Phi_2(y)\le\sum_{q\ge2}|E_q|\le\sum(f-1)\le\binom{k}{2}. \]
If $A=\{s:y_s>0\}$, the trace condition now gives
\[ k\|y\|_1/2=\sum_{s\in A,\,l\notin A}(y_s-y_l) \le 2|A|(k-|A|)+\Phi_2(y)\le k^2-k/2 . \]
\end{proof}

We now group the indices joined by crossings. Within each group
the spread of the $z_s$ will bound the total increase in mode
under repeated commutators. The sum of these bounds
controls the contribution of all components to a cyclic interval.

Draw an arrow $s\to l$ if $(s,l)\in E_q$ for some $q$. The connected
components of the underlying undirected graph are the \emph{crossing components}.
For a component $T$ let $b_T$ be the largest $q$ for which $D_q(z)$
contains a pair in $T\times T$, or zero if there is none. On the strictly
dominant sequence this equals
$\lfloor\max_{s\in T}z_s-\min_{s\in T}z_s\rfloor$.
We keep this integer fixed at the limit.
Let $g=v u_1^{-1}$, let $I$ consist of the sites in a
reduced word for $g$, and set $J=S\setminus I$.
If $\gamma_j=\epsilon_s-\epsilon_l$, set $B_j=b_{T(s)}+b_{T(l)}$, where
$T(s)$ denotes the component of $s$.

Only the modes at sites in $J$ will change. The first two estimates
control how far those modes can be shortened. The third bounds the
contribution of the unchanged sites in $I$.

\begin{lemma}\label{lem:modesum}
For either sign we have
\[ 2\sum_T b_T<4k,\qquad \sum_{j\in J} B_j<4k,\qquad \sum_{j\in I}(\pm n_j)_+<4k . \]
\end{lemma}
\begin{proof}
In each component take a simple path from an index maximizing $z_s$ to one
minimizing it. The inequalities $x_s-x_l<q<z_s-z_l$ add along
each directed run, so we may replace the run by a single arrow.
Backward arrows decrease the net drop in $z$, and the
forward arrows are vertex-disjoint. Summing over the forward arrows
and applying Lemma~\ref{lem:specshort} gives
\[ \sum_T b_T\le\sum_{s\to l}(z_s-z_l)\le\sum_{s\to l}(p_s-p_l)\le\|p\|_1<2k . \]

For a crossing write $\alpha=q\delta-(\epsilon_s-\epsilon_l)$.
By the inclusion in Lemma~\ref{lem:specshort}, the inversions
of $g$ are precisely $u_1\alpha$, and those of $g^{-1}$
are $-v\alpha$. Indeed inversion set inclusion means that
a reduced word for $u_1$ is a suffix of one for $v$, so
$\ell(v)=\ell(g)+\ell(u_1)$. Reflections in the inversions
of $g^{-1}$ generate the parabolic subgroup on $I$, by
induction along this reduced word. Conjugate by $w$ and pass to finite
permutations. The crossing transpositions and those along the edges
$\gamma_j$ for $j\in I$ generate the same group. Its orbits are
the components of either graph. If $J\ne\varnothing$, each component
of the cycle cut at $J$ has two incidences with deleted edges, counted
with multiplicity. Thus $\sum_{j\in J}B_j=2\sum_T b_T$ in this case,
proving the second estimate.

The supports of the roots $u_1\alpha$ cover $I$, as do
those of $-v\alpha$, again by a reduced word. For the perturbed weights we have
\[ \langle\lambda,(u_1\alpha)^\vee\rangle +\langle\nu,(-v\alpha)^\vee\rangle=b(p_s-p_l-q). \]
Both terms are nonnegative. In either cover take a minimal subcover. It
consists of the whole cycle alone or of intervals with distinct initial and
distinct final sites, since intervals sharing either end are nested.
Label the finite coordinates cyclically starting at $i+1$, so the
finite part of $\alpha_j$ is $\epsilon_j-\epsilon_{j+1}$.
Write $\rho_u$ for the finite permutation of $u$. A proper support
of $u_1\alpha$ runs from $\rho_{u_1}(l)$ through
$\rho_{u_1}(s)-1$, and one of $-v\alpha$ from $\rho_v(s)$
through $\rho_v(l)-1$. Thus in either minimal subcover the indices
$s$ are distinct and the indices $l$ are distinct. The sum of the
$p_s-p_l$ is at most $\|p\|_1$. Each root in the cover counts every
site of its support at least once. Summing and passing to the limit
bounds both $\sum_{j\in I}\lambda_j$ and $\sum_{j\in I}\nu_j$
by $(2k-1)b$ for the original weights.

To bound the modes we also need $\|\bar\eta\|_1$.
For the perturbed weights, follow the reduced word from $u_1$ to $v$ by
left multiplication. At a suffix $u$ set
$P_u=((a+b)z-\overline{u^{-1}\lambda})/b$.
We start with $P_{u_1}=p$. Each step $u\mapsto s_j u$
adds a crossing $u^{-1}\alpha_j=q\delta-(\epsilon_s-\epsilon_l)$.
Write $c=\lambda_j/b$. Pairing $u^{-1}\lambda$ with
the coroot of this crossing gives
$(\overline{u^{-1}\lambda})_s-(\overline{u^{-1}\lambda})_l
=aq-\lambda_j$. Consequently
\[ P_{s_j u}=P_u-c(\epsilon_s-\epsilon_l),\qquad (P_u)_s-(P_u)_l=c+q+(1+t)(z_s-z_l-q)\ge c . \]
Since $P_{s_j u}$ lies on the segment joining $P_u$ to the vector
obtained by interchanging entries $s,l$, its $\ell^1$-norm cannot
increase. Passing to the limit at $u=v$, we find
$\|\bar\eta\|_1/b=\lim\|P_v\|_1\le 2k-1$.

Finally $bn_j=\nu_j-\lambda_j-(\gamma_j,\bar\eta)$. Over any subset of the
directed cycle, the sum of the $(\gamma_j,\bar\eta)$ has absolute value at
most $\|\bar\eta\|_1$. Summing separately over positive and negative modes
on $I$ proves the last estimate.
\end{proof}

\subsection{The modes acting on a multiplicity space}
We return to the original weights. The estimate for arbitrary
$X$ below will give the final height bound. The change of weights
requires the sharper estimates at the roots $\pm\gamma_j$,
since the bounds must be summed over $j\in J$.

\begin{proposition}\label{prop:modeshort}
For $d\ge0$ and $X\in\mathfrak{sl}_k$, the operator $X(q)$ annihilates
$\mathcal M_d$ if $q>d+4k$. For $X$ in either root space of weight
$\pm\gamma_j$, it suffices that $q>d+B_j$.
\end{proposition}
\begin{proof}
We use a trilinear form to move an operator past the diagonal
action. Commutators can raise its mode. We arrange the PBW factors
so that in each term of an iterated commutator the matrix units on
either side of the inserted operator follow a path in a single
crossing component. The two paths may lie in different components.

Use subscripts for ranges of loop degrees and let
$\mathfrak b^\pm$ be the standard opposite Borel subalgebras.
Let $\mathfrak s$ be the
subalgebra consisting of the Cartan subalgebra, the imaginary
root spaces and all real root spaces with both indices in one
crossing component. Set
\[ \mathfrak u=\mathfrak g_{>0}\cap\operatorname{Ad}_{w}\mathfrak b^-,
 \qquad \mathfrak b_1=\operatorname{Ad}_{u_1^{-1}}\mathfrak b^+,\qquad
 \mathfrak b_2=\operatorname{Ad}_{C^{-1}u_2^{-1}}\mathfrak b^+. \]
By Lemma~\ref{lem:specshort} the diagonal map identifies $\mathfrak u$
with the direct sum of the quotients $\mathfrak g_{>0}/(\mathfrak
g_{>0}\cap\mathfrak b_r)$ for $r=1,2$. In degree $q$ the space
$\mathfrak u_q$ is spanned by the $E_{ls}(q)$ with $(s,l)\in D_q(z)$.
The two maps on coefficients are $P_{D_q(x)}U$ and
$P_{D_q(y)}(CUC^{-1})$. Each matrix unit in the first image of
$\mathfrak s_{>0}$ lifts to itself in $\mathfrak u\cap\mathfrak s$
because $D_q(x)\subseteq D_q(z)$. The kernel of the first map on
$\mathfrak u_q$ is spanned by the units for $E_q$, all in
$\mathfrak s$, and maps bijectively to the second quotient.
We can therefore prescribe the second component freely even after
restricting the source to $\mathfrak u\cap\mathfrak s$.

For highest vectors $v_\lambda,v_\mu$ write
$a_1=u_1^{-1}v_\lambda$ and $a_2=C^{-1}u_2^{-1}v_\mu$.
The preceding isomorphism decomposes $\mathfrak s\oplus\mathfrak g$ as a
direct sum of three subspaces
\[
 \operatorname{diag}(\mathfrak u\cap\mathfrak s),\qquad
 \mathfrak s_{\le0}\oplus\mathfrak g_{\le0},\qquad
 (\mathfrak s_{>0}\cap\mathfrak b_1)\oplus
 (\mathfrak g_{>0}\cap\mathfrak b_2).
\]
The third summand annihilates $a_1\otimes a_2$. Applying PBW in the indicated order, we obtain
\[ U(\mathfrak s)a_1\otimes V(\mu) = U(\operatorname{diag}(\mathfrak u\cap\mathfrak s))\, U(\mathfrak s_{\le0}\oplus\mathfrak g_{\le0})(a_1\otimes a_2). \]
The proof of Lemma~\ref{lem:modesum} shows that the reflections associated
with crossings generate $wW_Iw^{-1}$, which contains $wu_1=w
g^{-1}w^{-1}$. Their rank-one subalgebras lie in $\mathfrak s$, so
integrability implies $wv_\lambda\in U(\mathfrak s)a_1$.

Complete reducibility identifies a functional on the multiplicity space at
$\nu^\circ-d\delta$ with an intertwiner $V(\lambda)\otimes V(\mu)\to
V(\nu^\circ-d\delta)$. Pairing its values with the restricted
contragredient dual defines an invariant trilinear form $F$ on
$V(\lambda)\otimes V(\mu)\otimes V(\nu^\circ-d\delta)^\vee$.
Let $a_3$ be the $w$-translate of the lowest vector dual to
the highest line. Then $\mathfrak u$ kills $a_3$. The vanishing
slack gives total $x_i^\vee$-weight $d$ for the $a_j$, since $C$
has mode zero. By invariance,
$F(wv_\lambda,u,a_3)=F(v_\lambda,w^{-1}u,w^{-1}a_3)$.
Thus the contravariant form identifies $F(wv_\lambda,-,a_3)$
with the corresponding vector in \eqref{eq:prv}.

Insert $X(-q)$ on the second factor. For
$Y\in\mathfrak u\cap\mathfrak s$ and a tensor $\xi$ in the first
two factors, invariance and $Ya_3=0$ give
\[ F((1\otimes X(-q))\operatorname{diag}(Y)\xi,a_3) =F((1\otimes[X(-q),Y])\xi,a_3). \]
Iterating leaves only operators of nonpositive degree to the
right of the insertion. Use $z$ from any strictly dominant perturbation in our
sequence. A nonzero product of matrix units in $\mathfrak u\cap\mathfrak s$
follows a chain $s_0,\ldots,s_r$ in one component $T$ with modes
$q_i<z_{s_{i-1}}-z_{s_i}$. Summing these inequalities
bounds the total degree by $b_T$. In an iterated commutator with
$E_{sl}(-q)$, the products on the left and right therefore raise the mode
by at most $b_{T(s)}+b_{T(l)}$. This bound equals $B_j$ for either
direction $\pm\gamma_j$ and is less than $4k$ in general, including for
diagonal matrices.
A central term would require a nonzero trace of such a product
at total degree zero, subject to the same bound.
Thus for $q$ above the asserted bound every surviving
insertion has degree less than $-d$. The resulting total
$x_i^\vee$-weight is negative, so
$F(wv_\lambda,X(-q)u,a_3)=0$ for every $u\in V(\mu)$.
Taking contravariant adjoints proves the proposition.
\end{proof}

\subsection{Shortening the translation}
\begin{proof}[Proof of Theorem~\ref{main:D}]
We first shorten the modes $n_j$. Their sum must remain one
if they are to come from a new system of simple roots. We therefore
shorten a positive and a negative mode together, keeping both
absolute values above the bound of Proposition~\ref{prop:modeshort}
at depth $D$.

A \emph{transfer} acts on two sites in $J$ with modes of opposite signs
satisfying $|n_j|>D+B_j+1$ at both sites. It reduces their absolute values
by the same integer until one reaches its bound. Repeat until no such pair
remains. If there was a transfer, restore one unit to the absolute values in
the last pair. Write $n'_j$ for the resulting modes, unchanged on
$I$. The extra unit ensures that at the negative site of the last
pair even $|n'_j|-D-1$ exceeds the bound at depth zero. This will
give the lower bound on the new level.

We have
\[ \sum_j n'_j=1,\qquad \sum_j(-n'_j)_+<(k-1)D+9k . \]
Each transfer preserves the sum. If both signs occur, all modes of one sign
on $J$ satisfy their bounds before the final adjustment. At most $k-1$
sites have this sign. Their absolute values sum to at most
$(k-1)(D+1)+\sum_{j\in J}B_j$ on $J$ and less than $4k$ on $I$ by
Lemma~\ref{lem:modesum}. The negative parts have the smaller sum, and the
adjustment adds at most one.

The $\gamma_j$ form a cycle and $\sum_j(n_j-n'_j)=0$, so the equations
$\gamma_j(H)=n_j-n'_j$ have a traceless diagonal solution. Its coordinate
differences are integral. Translation by $H$ thus permutes the alcoves
even if $H$ is not a coroot. Simple transitivity of $W$ on alcoves gives
$w'\in W$ and a permutation $\pi$ of $S$ with
$w'\alpha_{\pi(j)}=\gamma_j+n'_j\delta$.

The signs $\sigma_j$ are unchanged. We choose the new weights so
that both the weight space and the powers in \eqref{eq:prv} stay
fixed. For a positive mode this requires keeping $\lambda_j$,
and for a negative mode it requires keeping $\nu_j$. Take
$\lambda'$ of the same grade as $\lambda$ and set
$\nu'=\lambda'+(w')^{-1}\eta-r\delta$, specifying the
labels by
\[ \lambda'_{\pi(j)}=\lambda_j-b(n'_j-n_j)_+,\qquad \nu'_{\pi(j)}=\nu_j-b(n_j-n'_j)_+ . \]
The two formulas for $\nu'$ agree since
$(\nu'_{\pi(j)}-\lambda'_{\pi(j)})-(\nu_j-\lambda_j)=b(n'_j-n_j)$. At a
site where $n'_j\ne n_j$ we have
$|n'_j|>D+B_j$, so $e_{\sigma_j w'\alpha_{\pi(j)}}$
kills $\mathcal M_0$ by Proposition~\ref{prop:modeshort}.
Since this space is nonzero, the corresponding
$\mathfrak{sl}_2$-weight
$\sigma_j(\nu'_{\pi(j)}-\lambda'_{\pi(j)})$ is nonnegative.
Thus the label that decreased is still at least the other label,
so $\lambda'$ and $\nu'$ are dominant. The level of $\lambda'$
is at most $a$. If $n'\ne n$, let $j$ be the site with negative mode
in the last transfer. After the final adjustment we have $|n'_j|\ge
D+B_j+2$.
The operator with finite root $-\gamma_j$ and mode
$|n'_j|-D-1>B_j$ kills $\mathcal M_0$ as well. The same
rank-one argument gives $\lambda'_{\pi(j)}-\nu'_{\pi(j)}
\ge(D+1)b$. If $n'=n$, $\lambda'$ has level $a$.
The root lattice condition follows since the Weyl group acts
trivially modulo $Q$.

Write $\psi_j=\sigma_j w\alpha_j$ and
$\psi'_j=\sigma_j w'\alpha_{\pi(j)}$. Denote by $\mathcal M'_d$
the space in \eqref{eq:prv} for
$(\lambda',\mu,\nu'+(r-d)\delta)$ with Weyl element $w'$.
The weight space in $V(\mu)$ and the powers $m_j+1$ are
unchanged. Where $\psi'_j\ne\psi_j$, the operator $e_{\psi'_j}$
kills $\mathcal M_d$ for $0\le d\le D$. Thus
$\mathcal M_d\subseteq\mathcal M'_d$ in this range.

For the reverse inclusion we compare all depths up to $d$ at
once, since positive Cartan modes raise the grade. Write
$\psi_j=\psi'_j+p_j\delta$, where $p_j=\sigma_j\gamma_j(H)\ge0$.
For every integer $d$ consider the maps $e_{\psi'_j}^{m_j+1}:V_d\to W_{j,d}$, where
\[ V_d=\bigoplus_{l\le d}V(\mu)_{\eta-l\delta},\qquad W_{j,d}=\bigoplus_{l\le d}V(\mu)_{\eta+(m_j+1)\psi'_j-l\delta}. \]
Grades are bounded above and weight multiplicities are finite, so these
spaces are finite-dimensional. Positive Cartan modes preserve them and
raise the grade. Hence
\[ U(t)=\exp\left(\sum_{n\ge1}(-1)^{n-1}t^n H(n)/n\right) \]
and its inverse act by finite sums on each vector of $V(\mu)$.

For a finite root vector $X_\gamma$,
$[H(n),X_\gamma(q)]=\gamma(H)X_\gamma(q+n)$.
Thus the exponent acts by $p_j\log(1+t\zeta)$ in the adjoint
action on the loop monomial of $e_{\psi'_j}$. Conjugation by $U(t)$
multiplies this monomial by $(1+t\zeta)^{p_j}$, whose highest term
raises the mode by $p_j$. Hence the maps
\[ t^{-p_j(m_j+1)}U(t)e_{\psi'_j}^{m_j+1}U(t)^{-1}:V_d\longrightarrow W_{j,d} \]
are polynomial in $1/t$, with constant terms nonzero scalar multiples
of $e_{\psi_j}^{m_j+1}$. Combine these maps into a single map from
$V_d$ to $\bigoplus_j W_{j,d}$. For $t\ne0$ its kernel is the
image under $U(t)$ of the joint kernel of the powers of $e_{\psi'_j}$.
At $1/t=0$ the rank can only drop. Since the joint kernels of both
families of root powers are graded, this gives
\[ \sum_{l\le d}\dim\mathcal M'_l\le\sum_{l\le d}\dim\mathcal M_l . \]
At $d=-1$ the right side vanishes, excluding occurrences above
$\nu'+r\delta$. At $d=D$ only nonnegative depths contribute.
Since $\mathcal M_l\subseteq\mathcal M'_l$ for $0\le l\le D$,
equality holds term by term, so the two spaces agree at each depth.
In particular $\mathcal M'_0\ne0$, proving the assertion about the top.

To bound the height, we need only control the individual root spaces
in Proposition~\ref{rep:cutoff}, even when $\beta'_d$ is large.
A positive root $\alpha$ of height at least $k^2(D+13)$
has the form $m\delta+\sum_{j\in K}\alpha_{\pi(j)}$, where
$\pi(K)$ is a proper cyclic interval, possibly empty, and
$m\ge k(D+13)$. Since $w'\delta=\delta$, the mode of
$w'\alpha$ is
\[ m+\sum_{j\in K}n'_j\ \ge\ m-\sum_j(-n'_j)_+\ >\ D+4k. \]
By Proposition~\ref{prop:modeshort}, the root
space of $w'\alpha$ annihilates $\mathcal M'_d=\mathcal M_d$ for $0\le
d\le D$. Conjugating by $(w')^{-1}$
and taking contravariant adjoints shows that every functional
in the coinvariant description of Proposition~\ref{rep:cutoff}
vanishes on $\mathfrak g_{-\alpha}U$ for all such $\alpha$.
These subspaces sum to the enveloping ideal of the truncation
since the discarded root spaces form a Lie ideal. Thus in each
degree $(\lambda',\mu,\beta'_d)$ under consideration the
whole component of $\T$ lies in $R_h$, even if
$h<H(\beta'_d)$. The dimension formula for arbitrary slices
in Theorem~\ref{main:B} gives the count.
\end{proof}

\begin{example}\label{ex:shortchange}
For $k=2$ and $n\ge5$, take
\[ \lambda=(2n,0),\qquad \mu=(1,0),\qquad \beta=(n^2,n^2-n), \]
where we give Dynkin labels for $\lambda,\mu$ and simple root
coefficients for $\beta$.
Then $\nu$ has Dynkin labels $(1,2n)$. Write $T$ for translation by
$\alpha_1^\vee$ in the affine Weyl group. Then
$\nu-\lambda=T^n\mu$. At $i=1$ take $u_1=v=T^{n-1}$
and $u_2=1$. There are no crossings. We have
$w=T^{1-n}$ and $\eta=T\mu=\mu-\alpha_0$, so the slack
is zero. For $D=3$ the modes change from $(2-2n,2n-1)$ to $(-5,6)$.
This interchanges the sites, with
\[ w'=T^{-2}s_1,\qquad \lambda'=(0,7),\qquad \nu'=(7,1),\qquad \beta'_0=(9,12). \]
For $0\le d\le3$ both joint kernels in \eqref{eq:prv} equal the full
weight space $V(\mu)_{\eta-d\delta}$, since
$\mu-\eta$ has degree zero at site one and the positive
modes in both tests exceed three. There is no weight above
$\eta$ in its string, so $r=0$. The four multiplicities
are $1,1,2,3$ by the basic character formula
\cite[Proposition~12.13]{Kac}.

The least heights needed at the top are $4n-3$ and $11$. The negative
parts of the modes sum to $2n-2$ before the change and $5$ afterwards.
Thus all roots above the indicated heights have positive mode after
conjugation and annihilate the top space. For sharpness, the coroot of
$(2n-1)\delta-\alpha_1$ pairs to $-1$ with $T^n\mu$, and that of
$6\delta-\alpha_0$ pairs to $-1$ with $T^{-3}\mu=\nu'-\lambda'$. In
each case the raising operator acts nontrivially on the weight line. By
contravariance the section does not vanish identically on $\mathfrak
g_{-\alpha}U$ for that root $\alpha$.
\end{example}

\subsection{Multiples of the Weyl vector}
Jeralds and Kumar proved the case $m=n=1$ of the following criterion
\cite[Theorem~6.2]{JKrho}. Biswal and Jeralds proved it up to a saturation
factor and at scale one for $k=2$ \cite[Theorem~1]{BJ}.
Lemma~\ref{lem:topshort} removes the factor for every $k$.

\begin{corollary}\label{cor:weyl}
Let $m\ge n\ge0$ be integers and $\nu$ dominant integral.
Then $V(\nu)$ occurs in $V(m\rho)\otimes V(n\rho)$ if and
only if $\nu-m\rho$ is a weight of $V(n\rho)$.
\end{corollary}
\begin{proof}
The coinvariants in Proposition~\ref{rep:cutoff} are a quotient
of $V(n\rho)$ with weights shifted by $m\rho$. This proves
necessity. Conversely, suppose $\nu-m\rho$ is a weight of $V(n\rho)$.
The case $n=0$ is immediate. For $n>0$, Theorem~1 of \cite{BJ} ensures
occurrence after a common positive integral scaling. Homogeneity then
implies that all slacks are nonnegative. By Lemma~\ref{lem:topshort},
$\nu^\circ=\nu+r\delta$ occurs without scaling and $r\ge0$.

Necessity applied to $\nu^\circ$ shows that $\nu^\circ-m\rho$ is a
weight of $V(n\rho)$. Lemma~9 of \cite{BJ} now supplies the strict
inequality required by \cite[Proposition~7(1)]{BJ}. Hence
$\nu^\circ-d\delta$ occurs for every $d\ge0$, in particular for $d=r$.
\end{proof}
Corollary~\ref{cor:weyl} settles \cite[Conjecture~2]{BJ} in affine type
$A$. Call a weight \emph{$\delta$-maximal} if no translate by a
positive integral multiple of $\delta$ is a weight of the
module. Translation by $\delta$ preserves dominance, so
the tops are precisely the dominant weights $m\rho+\eta$
with $\eta$ a $\delta$-maximal weight of $V(n\rho)$.
This proves \cite[Conjecture~4]{BJ} in affine type $A$.

\section*{Use of artificial intelligence}
ChatGPT 6.0 pro assisted in developing and checking mathematical arguments, writing and running exact computations for examples. 
GPT 6.3 Astra with Codex was used in revising the manuscript.

\bibliographystyle{amsplain}

\end{document}